\documentclass[10pt,reqno,a4paper]{amsart}
\usepackage{amsmath, amssymb, amsthm}
\usepackage{mathrsfs}
\numberwithin{equation}{section}
\usepackage{color}
\usepackage{hyperref}
\calclayout
\makeatletter
\def\subsection{\@startsection{subsection}{2}\z@
 {1.0\linespacing\@plus.3\linespacing}{.35\linespacing}
 {\normalfont\bfseries}}
\makeatother
\newtheorem{theorem}{Theorem}[section]

\newtheorem{lemma}[theorem]{Lemma}
\newtheorem{remark}{Remark}[section]

\newtheorem{prop}[theorem]{Proposition}
\hypersetup{hidelinks}
\newcommand{\R}{\mathbb R}
\newcommand{\B}{\mathcal B}
\newcommand{\Lcal}{\mathcal L}
\newcommand{\Kcal}{\mathcal K}
\newcommand{\norm}[1]{\left\|#1\right\|}
\newcommand{\ip}[2]{\left\langle #1,#2\right\rangle}

\newcommand{\RRm}{\mathscr R_m}\newcommand{\RRt}{\mathscr R_\theta}

\allowdisplaybreaks[2]
\begin{document}
\title[Uniform contact-wave stability and relaxation limit]{Uniform stability of viscous contact waves and relaxation limit for the hyperbolized Navier--Stokes--Fourier system}
\author{Yuxi Hu and Wen Sun}
 \thanks{\indent  Yuxi Hu, Department of Mathematics, China University of Mining and Technology, Beijing, 100083, P.R. China, yxhu86@163.com\\
 \noindent  Wen Sun,   Department of Mathematics, China University of Mining and Technology, Beijing, 100083, P.R. China, sunwen030509@163.com\\
 }
\begin{abstract}
We study the Cauchy problem for the one-dimensional compressible
Navier--Stokes--Fourier system with Cattaneo heat conduction and Maxwell
stress relaxation. For end states connected by a weak contact discontinuity,
we establish global existence and asymptotic stability of the corresponding
viscous contact wave. The initial fluid perturbations are assumed to be
small at order two, while the initial heat flux and viscous stress are
small in $H^1$ and in parameter-weighted $H^2$ norms, with weights given
by the square roots of the respective relaxation times. In particular,
their unweighted $H^2$ norms need not be uniformly small or even uniformly
bounded. Both the smallness threshold in these norms and the corresponding
global energy bound are independent of the two relaxation times in $(0,1]$.
The unweighted lower-order bounds follow from the relaxation equations,
and two Gaussian weighted estimates control
the entropy, pressure and velocity differences. No zero-mass condition or
compatibility with Fourier's and Newton's laws is required at the initial
time. The uniform estimates further yield the global-in-time relaxation
limit to the classical compressible Navier--Stokes--Fourier system as the
two relaxation times tend to zero independently, even for ill-prepared
initial heat flux and viscous stress. The fluid variables converge strongly
on bounded space-time sets, and the defects from the equilibrium
constitutive laws converge strongly in $L^2(0,\infty;L^2)$.
\\[1em]
\end{abstract}
\maketitle
\section{Introduction}\label{intro}
We consider the Cauchy problem for the one-dimensional compressible Navier--Stokes--Fourier system with relaxation. In Lagrangian coordinates, the conservation laws of mass,
momentum and total energy take the following form:
\begin{equation}\label{conservation}
\begin{cases}
v_t-u_x=0,\\
u_t+(p-S)_x=0,\\
\mathscr E_t+(pu+q-uS)_x=0.
\end{cases}
\end{equation}
Here, $v$, $u$ and $\theta$ denote the specific volume,
velocity and absolute temperature, respectively,
while $p$, $S$, $q$ and $\mathscr E$ denote the pressure,
viscous stress, heat flux and total energy, respectively.
To close the system, we need to specify the constitutive
relations for the heat flux $q$ and the viscous stress $S$.
In contrast to the classical Navier--Stokes--Fourier system,
in which $q$ and $S$ are determined by Fourier's law and
Newton's law of viscosity, respectively, we incorporate
relaxation effects into both heat conduction and viscous
stress by adopting Cattaneo's law and Maxwell's law (see \cite{HYZ}):
\begin{equation}\label{constitutive}
\begin{cases}
\tau_1 q_t+vq=-\kappa\theta_x,\\
\tau_2 S_t+vS=\mu u_x.
\end{cases}
\end{equation}
Here, $\tau_1>0$ and $\tau_2>0$ are the relaxation
parameters associated with heat flux and viscous stress,
respectively, while $\kappa>0$ and $\mu>0$ denote the
heat conductivity and viscosity coefficients, respectively.
Formally, as $\tau_1,\tau_2\to0$, these constitutive
relations reduce to Fourier's law and Newton's law
of viscosity.

For a polytropic ideal gas, the equation of state reads
\[
p=\frac{R\theta}{v},
\]
where $R>0$ is the specific gas constant.
Motivated by the thermodynamic formulation in \cite{HR} and following
\cite{HYZ}, the total energy accounting for
the relaxation effects is given by
\[
\mathscr E=C_v\theta+\frac{u^2}{2}
+\frac{\tau_1 q^2}{2\kappa\theta}
+\frac{\tau_2 S^2}{2\mu},
\]
where $C_v=R/(\gamma-1)$ is the specific heat at constant
volume and $\gamma>1$ is the adiabatic exponent.
Multiplying the momentum equation by $u$ and subtracting
the resulting kinetic energy equation from the total
energy equation in \eqref{conservation}, we obtain
\[
\left(C_v\theta+\frac{\tau_1q^2}{2\kappa\theta}\right)_t
+pu_x+q_x
=S\left(u_x-\frac{\tau_2}{\mu}S_t\right)
=\frac{vS^2}{\mu}.
\]
Eliminating $q_t$ from the above equation by Cattaneo's
law, we arrive at the following closed system for
$(v,u,\theta,q,S)$:
\begin{equation}\label{model}
\begin{cases}
v_t-u_x=0,\\
u_t+p_x-S_x=0,\\
H\theta_t-\dfrac{q}{\theta}\theta_x+pu_x+q_x
=\dfrac{vq^2}{\kappa\theta}+\dfrac{vS^2}{\mu},\\
\tau_1q_t+vq+\kappa\theta_x=0,\\
\tau_2S_t+vS-\mu u_x=0,
\end{cases}
\qquad x\in\R,\quad t>0,
\end{equation}
where
\[
H=H(\theta,q)=C_v-b_0(\theta,q),\qquad
b_0(\theta,q)=\frac{\tau_1q^2}{2\kappa\theta^2}.
\]

Let $X=(v,u,\theta,q,S)$. We consider the Cauchy
problem for \eqref{model} with initial data
\begin{equation}\label{initial}
\begin{aligned}
&X(0,x)=X_0(x)=(v_0,u_0,\theta_0,q_0,S_0)(x),\\
&\lim_{x\to\pm\infty}X_0(x)
=X_\pm:=(v_\pm,u_\pm,\theta_\pm,0,0),
\end{aligned}
\end{equation}
where $v_\pm>0$ and $\theta_\pm>0$.
Throughout this paper, the left end state $X_*:=X_-$
is kept fixed.

The large-time behavior of solutions to \eqref{model}--\eqref{initial} is closely related to the Riemann problem for the compressible Euler equations
\begin{equation}\label{euler}
 \begin{cases}
 v_t-u_x=0,\\
 u_t+p_x=0,\\
 (C_v\theta+u^2/2)_t+(pu)_x=0,
 \end{cases}
\end{equation}
with initial data for $W=(v,u,\theta)$ given by
\begin{equation}\label{riemann}
 W(0,x)=W_0^r(x)=\begin{cases}
 W_-=(v_-,u_-,\theta_-),& x<0,\\
 W_+=(v_+,u_+,\theta_+),& x>0.
 \end{cases}
\end{equation}
At $\tau_1=\tau_2=0$, the constitutive laws reduce to Fourier's and Newton's laws,
$q=-\kappa\theta_x/v$ and $S=\mu u_x/v$, and \eqref{model} becomes the classical
compressible Navier--Stokes--Fourier system. The large-time behavior of this system
is closely connected with the elementary waves of the associated Euler equations.
For viscous shock waves, the stability theory was initiated by Matsumura and
Nishihara \cite{MNshock}; see also the general theory in \cite{Goodman,LiuShock}.
For rarefaction waves, the asymptotic stability of solutions to the compressible
Navier--Stokes equations was established in a series of works, including
\cite{LXrarefaction,NYZrarefaction}. These results were extended to several
multidimensional settings; see, for example, \cite{LiWangWang2018,LiWangWang2022}.

The stability of contact discontinuities requires a different treatment. Huang,
Matsumura and Xin \cite{HMX} proved the nonlinear stability of a weak viscous
contact wave under a zero excess-mass condition. For general perturbations, the
interaction with diffusion waves in the other characteristic fields was handled by
Huang, Xin and Yang \cite{HXY}. Further decay estimates and refinements for the
contact-wave problem were obtained in \cite{LWX}. A key development for composite
patterns is due to Huang, Li and Matsumura \cite{HLM}: by means of a heat-kernel
weighted estimate, they proved the stability of a viscous contact wave and of its
superposition with two rarefaction waves. Related stability results for contact
waves and contact--rarefaction combinations can be found in \cite{Hong,HuangWang}.
More recently, Kang, Vasseur and Wang \cite{KangVWW} established the
large-time stability of generic Riemann profiles for the classical
Navier--Stokes--Fourier system, including a shock, a contact wave and a rarefaction
wave. These works provide the principal parabolic-fluid background for the present
study.

The asymptotic stability of nonlinear waves has also been
extensively investigated for hyperbolic relaxation systems.
For scalar conservation laws with an artificial heat flux
governed by Cattaneo's law, Nakamura and Kawashima \cite{NK}
established the existence and asymptotic stability of
viscous shock waves, and further investigated the associated
convergence rates and relaxation limit.
Subsequently, Nakamura, Nakamura and Kawashima \cite{NNK}
proved the asymptotic stability of rarefaction waves both
in the whole space and in the half space.
The results on rarefaction waves were further extended
by Bai, He and Zhao \cite{BHZ} to initial perturbations
which may have large higher-order derivative norms.
Further developments concerning viscous shock waves include
the half-space problem studied in \cite{BFZ} and the case
of non-convex fluxes considered in \cite{DZ}.

For compressible fluid dynamics, Hu and Racke \cite{HR}
developed a hyperbolized compressible Navier--Stokes model
incorporating both Cattaneo heat-flux relaxation and
Maxwell stress relaxation, and established global
well-posedness and asymptotic stability near a constant
equilibrium, as well as a finite-time relaxation limit. The
thermodynamic closure in \cite{HR} differs from that in
\eqref{model}. For blow-up results for related relaxed models, see \cite{HRB}.
For the isentropic compressible Navier--Stokes system with
Maxwell stress relaxation, Hu and Wang \cite{HW} proved
the asymptotic stability of rarefaction waves, while
Guan and Hu \cite{GH} established the asymptotic stability
of composite waves consisting of a viscous shock wave
and a rarefaction wave, together with a global-in-time
relaxation limit.
For a related non-isentropic model with both heat-flux and stress
relaxation, Hu and Zhao \cite{HZ} investigated global
well-posedness and the relaxation limit for an
initial-boundary value problem.
More recently, for the full relaxation system \eqref{model},
Hu, Yuan and Zhang \cite{HYZ} established the asymptotic
stability of rarefaction waves under smallness assumptions
on the initial perturbation and wave strength.
In contrast to the genuinely nonlinear characteristic
fields associated with rarefaction waves, the present
paper is concerned with viscous contact waves associated
with the linearly degenerate characteristic field of
the corresponding Euler system.

To describe the corresponding Riemann solution, let $\sigma$ denote the speed of a discontinuity and write $[f]=f_+-f_-$. The Rankine--Hugoniot conditions read
\begin{equation}\label{RH}
\begin{cases}
-\sigma[v]-[u]=0,\\
-\sigma[u]+[p]=0,\\
-\sigma[C_v\theta+u^2/2]+[pu]=0 .
\end{cases}
\end{equation}
Since $\lambda_2=0$ in Lagrangian coordinates, \eqref{RH} reduces to $[u]=[p]=0$ for a contact discontinuity. Hence the contact curve through $W_-$ is
\[
 C_2(W_-)=\{(v,u,\theta):v,\theta>0,\ u=u_-,\ R\theta/v=p_-\}.
\]
Suppose that $W_+\in C_2(W_-)$. Denote the strength of the contact discontinuity by $\delta=|\theta_+-\theta_-|$ and set
\begin{equation}\label{ends}
\begin{aligned}
u_-&=u_+=u_m,\\
\frac{R\theta_-}{v_-}&=\frac{R\theta_+}{v_+}=p_m.
\end{aligned}
\end{equation}
Then \eqref{euler}--\eqref{riemann} admits the stationary solution
\[
 (v^r,u^r,\theta^r)(t,x)=
 \begin{cases}(v_-,u_m,\theta_-),&x<0,\\
 (v_+,u_m,\theta_+),&x>0.
 \end{cases}
\]
For $\delta>0$ and any continuous temperature
$\theta(t,\cdot)$, we have
\[
\delta\leq|\theta_+-\theta(t,0)|
+|\theta(t,0)-\theta_-|
\leq 2\|\theta(t)-\theta^r(t)\|_\infty.
\]
Thus, unlike the case of rarefaction waves, the solution
cannot converge uniformly to the Euler contact
discontinuity. Instead, the appropriate asymptotic
state is expected to retain the diffusive structure
induced by heat conduction.

To describe this diffusion layer, we follow the
construction of viscous contact waves for the classical
Navier--Stokes--Fourier system, see \cite{HMX,HLM}. Since the pressure is
constant across the contact discontinuity, we impose
\[
\frac{R\Theta}{V}=p_m.
\]
Together with the mass conservation equation
$V_t=U_x$, this yields
\[
V=\frac{R}{p_m}\Theta,\qquad
U_x=\frac{R}{p_m}\Theta_t.
\]
Keeping the leading-order terms in the temperature
equation of the classical Navier--Stokes--Fourier
system, we obtain
\[
(C_v+R)\Theta_t
=\frac{\kappa p_m}{R}
\left(\frac{\Theta_x}{\Theta}\right)_x.
\]

Although the system \eqref{model} incorporates
relaxation effects in both heat flux and viscous stress,
their leading-order constitutive behavior on the
large-time diffusive scale is still governed by
Fourier's law and Newton's law of viscosity,
respectively. It is therefore natural to adopt the
same leading-order diffusion layer as in the classical
Navier--Stokes--Fourier system.

More precisely, let $\Theta$ be the monotone
self-similar solution of the nonlinear diffusion equation
\begin{equation}\label{diffusion}
\begin{cases}
\displaystyle
\Theta_t=d\left(\frac{\Theta_x}{\Theta}\right)_x,\\[4pt]
\Theta(t,\pm\infty)=\theta_\pm,
\end{cases}
\end{equation}
where $d=\kappa p_m/[R(C_v+R)]$.
The leading-order asymptotic state for the fluid
variables is then defined by
\begin{equation}\label{target}
W^a(t,x)=
\left(\frac{R}{p_m}\Theta(t,x),\,u_m,\,\Theta(t,x)\right).
\end{equation}

We use the notation $H^k=H^k(\R)$, $\|\cdot\|_p=\|\cdot\|_{L^p(\R)}$ and $\int=\int_\R$. Positive constants denoted by $C$ may depend on the fixed left state and the fixed gas and transport constants but are independent of time, the small data and both relaxation times, unless otherwise stated. We write $f\asymp g$ if $cg\le f\le Cg$. Let $W_0=(v_0,u_0,\theta_0)$ and denote by $W_0^r=(v_0^r,u_0^r,\theta_0^r)$ the step function in \eqref{riemann}. Set
\begin{equation}\label{Izero}
\begin{aligned}
 I_0={}&\|W_0-W_0^r\|_2+\|\partial_xW_0\|_{H^1}
        +\|(q_0,S_0)\|_{H^1}\\
 &+\sqrt{\tau_1}\|q_0\|_{H^2}+\sqrt{\tau_2}\|S_0\|_{H^2}.
\end{aligned}
\end{equation}
We first state the uniform stability result.
\begin{theorem}\label{thm}
Let $0<\tau_1,\tau_2\le1$ and suppose that \eqref{ends} holds. Assume that
\[
\begin{aligned}
W_0-W_0^r&\in L^2,\\
 \partial_x W_0&\in H^1,\\
 (q_0,S_0)&\in H^2.
\end{aligned}
\]
There exists $\varepsilon_0>0$,
independent of $\tau_1,\tau_2$, such that if the weighted initial
size $I_0$ in \eqref{Izero} satisfies $I_0+\delta\le\varepsilon_0$,
then \eqref{model}--\eqref{initial} admits a unique global strong
solution satisfying
\begin{equation}\label{physical}
\begin{aligned}
W-W_0^r&\in C([0,\infty);L^2),\\
 W_x&\in C([0,\infty);H^1),\\
 (q,S)&\in C([0,\infty);H^2),\\
 X_t&\in C([0,\infty);H^1).
\end{aligned}
\end{equation}
Let $(V,U,\Theta,\bar q,\bar S)$ be given by \eqref{profile} and write
\[
 z=(v-V,u-U,\theta-\Theta),\qquad (r,w)=(q-\bar q,S-\bar S).
\]
Then, with $\omega$ as in Section~\ref{profiles},
\begin{equation}\label{uniform}
\begin{aligned}
 &\sup_{t\ge0}\big(\|z\|_{H^2}^2+\|(r,w)\|_{H^1}^2
       +\tau_1\|r\|_{H^2}^2+\tau_2\|w\|_{H^2}^2\big)\\
 &\quad+\int_0^\infty\big(\|z_x\|_{H^1}^2+\|(r,w)\|_{H^2}^2
               +\|\omega z\|_2^2\big)\,dt
 \le C(I_0^2+\delta^2).
\end{aligned}
\end{equation}
For each pair of positive relaxation times,
\[
 \lim_{t\to\infty}\|(W(t)-W^a(t),q(t),S(t))\|_{W^{1,\infty}(\R)}=0 .
\]
\end{theorem}
\begin{remark}
We emphasize that the spatial derivatives in \eqref{Izero}
are taken on $W_0$ itself rather than on $W_0-W_0^r$,
since $W_0^r$ is discontinuous.
Moreover, neither $L^1$ integrability nor a zero-mass condition is
imposed on the initial perturbation $W_0-W_0^r$, and no compatibility
conditions of the form
\[
q_0=-\frac{\kappa}{v_0}\theta_{0x},
\qquad
S_0=\frac{\mu}{v_0}u_{0x}
\]
are required.
In particular, the heat flux and viscous stress may be ill-prepared:
their initial deviations from the equilibrium constitutive laws need not
tend to zero with the relaxation times. The smallness of the initial
heat flux and viscous stress in $H^1$ is unweighted, whereas their
higher-order smallness is measured by
$\sqrt{\tau_1}\|q_0\|_{H^2}$ and
$\sqrt{\tau_2}\|S_0\|_{H^2}$. Thus \eqref{Izero} permits the
unweighted $H^2$ norms of $q_0$ and $S_0$ to grow as the respective
relaxation times vanish. In the classical system, the equilibrium
initial heat flux and stress determined by $W_0$ belong to $H^1$
under the stated macroscopic regularity and need not belong to $H^2$.
At zero relaxation times they are no longer independent initial data.
This explains the compatibility of the weighted smallness condition
with the regularity of the classical system.
\end{remark}

We next establish the relaxation limit. Write $\boldsymbol{\tau}
=(\tau_1,\tau_2)$ and use the superscript $\boldsymbol{\tau}$ for
solutions of \eqref{model}. The limiting equations for
$W^0=(v^0,u^0,\theta^0)$ are the classical compressible
Navier--Stokes--Fourier system
\begin{equation}\label{classicalNSF}
\begin{cases}
 v^0_t-u^0_x=0,\\
 u^0_t+p^0_x=\displaystyle\mu\left(\frac{u^0_x}{v^0}\right)_x,\\
 C_v\theta^0_t+p^0u^0_x=
 \displaystyle\kappa\left(\frac{\theta^0_x}{v^0}\right)_x+
 \frac{\mu (u^0_x)^2}{v^0}.
\end{cases}
\end{equation}
Here $p^0=R\theta^0/v^0$. For convenience, set
\[
 q^0=-\kappa\theta^0_x/v^0,\qquad S^0=\mu u^0_x/v^0.
\]

\begin{theorem}[Global relaxation limit]\label{thm:relaxation}
Let the assumptions of Theorem~\ref{thm} hold uniformly for
$0<\tau_1,\tau_2\le1$. More precisely, fix the initial fluid variables
$W_0$, and allow the initial heat flux and stress
$(q_0^{\boldsymbol{\tau}},S_0^{\boldsymbol{\tau}})\in H^2$
to depend on $\boldsymbol{\tau}$. Assume that
\[
\begin{aligned}
 \mathcal I_0:={}&\|W_0-W_0^r\|_2+\|\partial_xW_0\|_{H^1}\\
 &+\sup_{0<\tau_1,\tau_2\le1}\Big(
 \|(q_0^{\boldsymbol{\tau}},S_0^{\boldsymbol{\tau}})\|_{H^1}
 +\sqrt{\tau_1}\|q_0^{\boldsymbol{\tau}}\|_{H^2}
 +\sqrt{\tau_2}\|S_0^{\boldsymbol{\tau}}\|_{H^2}\Big),\\
 &\mathcal I_0+\delta\le\varepsilon_0 .
\end{aligned}
\]
Then \eqref{classicalNSF} with $W^0(0)=W_0$ admits a unique global
strong solution in the class specified below. With
$z^0=W^0-(V,U,\Theta)$ and
$y^0=(q^0-\bar q,S^0-\bar S)$, one has
\begin{equation}\label{limitregularity}
\begin{aligned}
 &z^0\in L^\infty(0,\infty;H^2)\cap
          C([0,\infty);H^1),\qquad
 z^0_t,z^0_x\in L^2(0,\infty;H^1),\\
 &y^0\in L^\infty(0,\infty;H^1)\cap L^2(0,\infty;H^2),
\end{aligned}
\end{equation}
with $v^0,\theta^0$ bounded above and away from zero, and
\begin{equation}\label{limitbound}
\begin{aligned}
 &\mathop{\rm ess\,sup}_{t\ge0}
   (\|z^0(t)\|_{H^2}^2+\|y^0(t)\|_{H^1}^2)\\
 &\quad+\int_0^\infty
 (\|z^0_x\|_{H^1}^2+\|z^0_t\|_{H^1}^2+
   \|y^0\|_{H^2}^2+\|\omega z^0\|_2^2)\,dt
 \le C(\mathcal I_0^2+\delta^2).
\end{aligned}
\end{equation}
As $(\tau_1,\tau_2)\to(0,0)$ independently,
for every $T>0$, every bounded interval $J\subset\R$ and every
$0\le s<2$,
\begin{equation}\label{limitconvergence}
\begin{aligned}
 W^{\boldsymbol{\tau}}&\longrightarrow W^0
      &&\text{in }C([0,T];H^s(J)),\\
 (q^{\boldsymbol{\tau}},S^{\boldsymbol{\tau}})
      &\longrightarrow(q^0,S^0)
      &&\text{in }L^2(0,T;H^s(J)).
\end{aligned}
\end{equation}
In addition, for every $0<t_0<T$ the flux and stress converge in
$C([t_0,T];L^2(J))$. The constitutive defects satisfy the global estimate
\begin{equation}\label{defectbound}
\begin{aligned}
 &\left\|q^{\boldsymbol{\tau}}+
      \frac{\kappa\theta^{\boldsymbol{\tau}}_x}{v^{\boldsymbol{\tau}}}
       \right\|_{L^2(0,\infty;L^2)}
 \le C\sqrt{\tau_1}(\mathcal I_0+\delta),\\
 &\left\|S^{\boldsymbol{\tau}}-
      \frac{\mu u^{\boldsymbol{\tau}}_x}{v^{\boldsymbol{\tau}}}
       \right\|_{L^2(0,\infty;L^2)}
 \le C\sqrt{\tau_2}(\mathcal I_0+\delta).
\end{aligned}
\end{equation}
The limiting solution also satisfies
\[
 \lim_{t\to\infty}\left(
     \|W^0(t)-W^a(t)\|_{W^{1,\infty}}
     +\|(q^0,S^0)(t)\|_\infty\right)=0.
\]
\end{theorem}
\begin{remark}
The convergence in \eqref{limitconvergence} holds on every finite time
interval for the same global limiting solution, with the global bound
\eqref{limitbound} and the global space-time defect estimate
\eqref{defectbound}. No relation between the two relaxation parameters
is required. In general the relaxing variables cannot converge
uniformly up to $t=0$ for ill-prepared data, and we do not claim
convergence of the fluid perturbations uniformly over all $t\ge0$.
\end{remark}
To obtain an approximate solution satisfying the mass equation, we replace $u_m$ in \eqref{target} by a velocity $U$ such that $U_x=V_t$, where $V=R\Theta/p_m$. Since $U(t,\pm\infty)=u_m$, the gradient $U_x$ changes sign for a nonconstant contact wave. Thus the monotonicity used for rarefaction waves in \cite{HYZ} is lost.

Writing $(\phi,\psi,\zeta)=(v-V,u-U,\theta-\Theta)$, we encounter in the relative entropy estimate the integral
\begin{equation}\label{difficulty}
 \int_0^t\!\!\int\frac{e^{-2\alpha x^2/(1+\sigma)}}{1+\sigma}
 (\phi^2+\psi^2+\zeta^2)\,dx\,d\sigma,\qquad \alpha>0 .
\end{equation}
Taking the spatial supremum of the weight would give a logarithmic loss. We use the heat kernel estimate of \cite{HLM} for the entropy difference and a second weighted estimate for the pressure and velocity differences. Together they control \eqref{difficulty}. The relaxation equations and the momentum equation then yield the dissipation of the macroscopic gradients.

Another major difficulty is to establish uniform estimates with
respect to the two independent relaxation parameters under the
weighted smallness condition \eqref{Izero}. Unlike the standard
small-data framework, the unweighted $H^2$ norms of the heat flux
and viscous stress are not required to be uniformly small or even
uniformly bounded as the relaxation parameters tend to zero.
This creates additional difficulties in controlling the nonlinear
terms and high-order commutators. To overcome these difficulties,
we exploit the interplay between the weighted high-order energy
and the unweighted space-time dissipation. Moreover, by making
essential use of the relaxation structure, we recover uniform
unweighted $H^1$ estimates for the heat flux and viscous stress
and derive the dissipation of the macroscopic variables.
These estimates allow us to close the nonlinear energy estimates
uniformly in both relaxation parameters and further establish
the global relaxation limit without imposing the initial
Fourier and Newton constitutive relations.

The rest of the paper is organized as follows.
In Section~\ref{profiles}, we construct the approximate viscous
contact wave and derive estimates for its residual terms.
Section~\ref{reform} is devoted to the perturbation equations
and the continuation criterion.
In Section~\ref{apriori}, we establish the uniform a priori
estimates.
The proof of Theorem~\ref{thm} is completed in
Section~\ref{finish}.
Finally, in Section~\ref{relaxation}, we establish the global
relaxation limit.
\section{The viscous contact wave}\label{profiles}
\subsection{Construction of the wave}
Since the pressure is constant across the contact discontinuity, we set
\[
 V=\frac{R}{p_m}\Theta .
\]
Following Huang, Li and Matsumura \cite[(1.7)--(1.10)]{HLM}, we determine $U$ and $\Theta$ from the mass equation and the leading terms of the energy equation,
\[
 \begin{cases}
 V_t-U_x=0,\\[2pt]
 \displaystyle C_v\Theta_t+p_m U_x
       =\kappa\left(\frac{\Theta_x}{V}\right)_x .
 \end{cases}
\]
Substituting $U_x=R\Theta_t/p_m$ into the second equation, we obtain
\[
 (C_v+R)\Theta_t=\frac{\kappa p_m}{R}
       \left(\frac{\Theta_x}{\Theta}\right)_x .
\]
With the prescribed end states this gives \eqref{diffusion}. For existence, uniqueness and monotonicity of the positive self-similar solution we refer to \cite[(1.8)--(1.9)]{HLM} and the references therein. Write
\[
 \Theta(t,x)=\vartheta\left(\frac{x}{\sqrt{1+t}}\right).
\]
Then $\vartheta$ is increasing if $\theta_-<\theta_+$, decreasing if $\theta_->\theta_+$, and constant if $\theta_-=\theta_+$.

We integrate $U_x=V_t$ with $U(t,-\infty)=u_m$ and use the Fourier and Newtonian laws for $\bar q$ and $\bar S$, respectively. This gives the profile $\B=(V,U,\Theta,\bar q,\bar S)$, where
\begin{equation}\label{profile}
 \begin{aligned}
 V&=\frac{R}{p_m}\Theta,\\
 U&=u_m+\frac{\kappa}{C_v+R}\frac{\Theta_x}{\Theta},\\
 \bar q&=-\kappa\frac{\Theta_x}{V},\\
 \bar S&=\mu\frac{U_x}{V}.
 \end{aligned}
\end{equation}
In particular,
\begin{equation}\label{contactid}
 \begin{cases}
 V_t-U_x=0,\\
 C_v\Theta_t+p_mU_x+\bar q_x=0 .
 \end{cases}
\end{equation}
The last two equations of \eqref{model} now have errors $\tau_1\bar q_t$ and $\tau_2\bar S_t$, respectively.

\subsection{Decay estimates}
Put $s=1+t$ and $\xi=x/\sqrt{s}$. Since $\vartheta$ lies between the two positive end temperatures, the profile equation is a smooth first-order system for $\vartheta$ and $(\ln\vartheta)'$. We use this system to extend the Gaussian bounds in \cite[(1.9)]{HLM} to the mixed derivatives needed to estimate the relaxation errors in $H^2$.
\begin{lemma}\label{contactlemma}
Let $\delta$ be sufficiently small. For nonnegative integers $j,k$ in any fixed finite range, there are constants $c>0$ and $C_{j,k}>0$, independent of $\delta$ and $t$, such that
\begin{equation}\label{gauss}
\begin{aligned}
|\partial_x^j\partial_t^k\Theta|&\le C_{j,k}\delta s^{-j/2-k}e^{-cx^2/s}\quad (j+2k\ge1),\\
|\Theta-\theta_\pm|&\le C\delta e^{-cx^2/s}\quad(\pm x\ge0),\\
|\partial_x^j\partial_t^k(U-u_m)|&\le C_{j,k}\delta s^{-(j+1)/2-k}e^{-cx^2/s}.
\end{aligned}
\end{equation}
\end{lemma}
\begin{proof}
By \eqref{diffusion}, the logarithmic derivative $Y=(\ln\vartheta)'$ satisfies
\[
 2dY'=-\xi\vartheta Y.
\]
Hence
\[
 Y(\xi)=Y(0)\exp\left\{-\frac{1}{2d}\int_0^\xi z\vartheta(z)\,dz\right\}.
\]
Since $0<c_0\le\vartheta\le C_0$, monotonicity gives
\[
 \delta=\int_\R\vartheta|Y|\,d\xi
 \ge c_0|Y(0)|\int_\R e^{-C_0\xi^2/(4d)}\,d\xi .
\]
It follows that $|Y(\xi)|\le C\delta e^{-c\xi^2}$. Integrating $\vartheta'=\vartheta Y$ towards the corresponding end state gives the second estimate in \eqref{gauss}. Successive differentiation of the equations for $\vartheta'$ and $Y'$ yields, for $r\ge0$,
\[
 |\vartheta^{(r+1)}(\xi)|+|Y^{(r)}(\xi)|
 \le C_r\delta e^{-c\xi^2},
\]
where $c$ may be decreased for finitely many orders. Applying the identities
\[
 \begin{aligned}
 \partial_x\big(s^{-\beta}F(\xi)\big)
 &=s^{-\beta-1/2}F'(\xi),\\
 \partial_t\big(s^{-\beta}F(\xi)\big)
 &=-s^{-\beta-1}\left(\beta F(\xi)+\frac{\xi}{2}F'(\xi)\right)
 \end{aligned}
\]
to $\Theta=\vartheta(\xi)$ and $U-u_m=\kappa s^{-1/2}Y(\xi)/(C_v+R)$ proves the remaining estimates.
\end{proof}
By \eqref{gauss} and the product rule, for $j,k\ge0$ of any prescribed finite orders,
\begin{equation}\label{qSdecay}
\begin{aligned}
 |\partial_x^j\partial_t^k \bar q|&\le C\delta s^{-(1+j)/2-k}e^{-cx^2/s},\\
 |\partial_x^j\partial_t^k \bar S|&\le C\delta s^{-1-j/2-k}e^{-cx^2/s}.
\end{aligned}
\end{equation}
Fix $\alpha>0$ so small that $4\alpha$ is less than the Gaussian exponents in \eqref{gauss} and \eqref{qSdecay} for the orders used below. Set
\[
 \begin{aligned}
 \omega(t,x)&=s^{-1/2}e^{-\alpha x^2/s},\\
 K(t,x)&=C_K\delta s^{-1/2}e^{-4\alpha x^2/s}.
 \end{aligned}
\]
For $C_K$ sufficiently large we have
\begin{equation}\label{weightbound}
\begin{aligned}
|\bar q|+|\bar S|+|\B_t|+\sum_{i=1}^3|\partial_x^i\B|&\le K,\\
 K^2&\le C\delta^2\omega^2,\\
 |U_x|&\le C\delta\omega^2.
\end{aligned}
\end{equation}
\subsection{Residual estimates}
Put $P=R\Theta/V=p_m$, $\bar b_0=b_0(\Theta,\bar q)$ and $H_B=C_v-\bar b_0$. By \eqref{profile} and \eqref{contactid}, the viscous contact wave satisfies
\begin{equation}\label{backsys}
 \begin{cases}
 V_t-U_x=0,\\
 U_t+P_x-\bar S_x=\RRm,\\
 H_B\Theta_t-(\bar q/\Theta)\Theta_x+PU_x+\bar q_x=
 V\bar q^2/(\kappa\Theta)+V\bar S^2/\mu+\RRt,\\
 \tau_1\bar q_t+V\bar q+\kappa\Theta_x=L_q,\\
 \tau_2\bar S_t+V\bar S-\mu U_x=L_S.
 \end{cases}
\end{equation}
where
\begin{align}
 \RRm&=U_t-\bar S_x
 =\left(\frac{\kappa}{C_v+R}-\mu\right)\left(\frac{U_x}{V}\right)_x,\label{resdef}\\
 \RRt&=-\frac{\tau_1\bar q^2}{2\kappa\Theta^2}\Theta_t-\frac{V\bar S^2}{\mu},\\
 L_q&=\tau_1\bar q_t,\\
 L_S&=\tau_2\bar S_t.
\end{align}
The expression for $\RRt$ follows from the cancellation
\[
 \frac{\bar q}{\Theta}\Theta_x+\frac{V\bar q^2}{\kappa\Theta}
 =\frac{\bar q}{\kappa\Theta}(\kappa\Theta_x+V\bar q)=0.
\]
\begin{lemma}\label{reslemma}
Put $\Lcal=(\RRm,\RRt,L_q,L_S)$. For $j=0,1,2$ and $1\le p\le\infty$, we have
\begin{equation}\label{profilebudget}
\begin{aligned}
 \|\partial_x^j(\RRm,L_q)\|_p&\le C\delta s^{-3/2-j/2+1/(2p)},\\
 \|\partial_x^j L_S\|_p&\le C\delta s^{-2-j/2+1/(2p)},\\
 \|\partial_x^j\RRt\|_p&\le C\delta^2 s^{-2-j/2+1/(2p)}.
\end{aligned}
\end{equation}
In particular,
\begin{align}
 R_2:=\int_0^\infty\|\Lcal\|_{H^2}^2\,dt&\le C\delta^2,\label{R2}\\
 R_{4/3}:=\int_0^\infty\|\Lcal\|_1^{4/3}\,dt&\le C\delta^{4/3}.\label{R43}
\end{align}
\end{lemma}
\begin{proof}
Since $\Theta_t/\Theta=V_t/V=U_x/V$, differentiating $U$ in \eqref{profile} gives
\[
 \begin{aligned}
 U_t&=\frac{\kappa}{C_v+R}\partial_x\left(\frac{U_x}{V}\right),\\
 \RRm&=\left(\frac{\kappa}{C_v+R}-\mu\right)\partial_x\left(\frac{U_x}{V}\right).
 \end{aligned}
\]
By \eqref{gauss} and \eqref{qSdecay}, this term and $L_q$ are bounded by $C\delta s^{-3/2}e^{-cx^2/s}$, while $L_S$ is bounded by $C\delta s^{-2}e^{-cx^2/s}$. For the temperature error the leading terms cancel by \eqref{contactid}. Thus
\[
 |\RRt|\le C\big(|\bar q|^2|\Theta_t|+|\bar S|^2\big)
 \le C\delta^2s^{-2}e^{-cx^2/s}.
\]
Each spatial derivative contributes a further factor $s^{-1/2}$ by the product rule. Since $\|e^{-cx^2/s}\|_p=C_p s^{1/(2p)}$, this proves \eqref{profilebudget}. In particular,
\[
\begin{aligned}
\|\Lcal\|_{H^2}^2&\le C\delta^2s^{-5/2},\\
\|\Lcal\|_1^{4/3}&\le C\delta^{4/3}s^{-4/3}.
\end{aligned}
\]
Integrating over $(0,\infty)$ proves \eqref{R2} and \eqref{R43}.
\end{proof}
\begin{remark}
For $\delta>0$ the heat flux of the profile satisfies
\[
\begin{aligned}
\bar q(t,x)&=s^{-1/2}\bar q(0,x/\sqrt{s}),\\
\|\bar q(t)\|_2^2&=s^{-1/2}\|\bar q(0)\|_2^2 .
\end{aligned}
\]
Thus $\bar q\notin L^2(0,\infty;L^2)$. We consequently estimate $q-\bar q$ in this space.
\end{remark}
\subsection{Comparison with the Riemann data}
Let $W_B=(V,U,\Theta)$. We shall use the following estimates at $t=0$ and as $t\to\infty$.
\begin{lemma}\label{matching}
For small $\delta$ we have
\begin{align}
 \|W_B(0)-W_0^r\|_2+\|\partial_x W_B(0)\|_{H^1}
 +\|(\bar q,\bar S)(0)\|_{H^2}&\le C\delta,\label{matchzero}\\
 \lim_{t\to\infty}\big(\|W_B(t)-W^a(t)\|_{W^{1,\infty}}+
 \|(\bar q,\bar S)(t)\|_{W^{1,\infty}}\big)&=0.\label{matchinf}
\end{align}
\end{lemma}
\begin{proof}
For $\pm x>0$, by \eqref{gauss} and \eqref{qSdecay},
\[
 |W_B(0,x)-W_\pm|+\sum_{j=1}^3|\partial_x^j W_B(0,x)|
 +\sum_{j=0}^2|\partial_x^j(\bar q,\bar S)(0,x)|\le C\delta e^{-cx^2}.
\]
Integrating the square on each half-line gives \eqref{matchzero}. Since $W_B-W^a=(0,U-u_m,0)$, we also have
\[
 \|W_B-W^a\|_\infty+\|(\bar q,\bar S)\|_\infty\le C\delta s^{-1/2}.
\]
Differentiation in $x$ and another application of \eqref{gauss} and \eqref{qSdecay} yield
\[
 \|\partial_x(W_B-W^a)\|_\infty+\|(\bar q_x,\bar S_x)\|_\infty
 \le C\delta s^{-1}.
\]
This proves \eqref{matchinf}.
\end{proof}
\section{Reformulation and local existence}\label{reform}
\subsection{Equations for the perturbation}
Let
\[
 Z=(\phi,\psi,\zeta,r,w)=(v-V,u-U,\theta-\Theta,q-\bar q,S-\bar S),
 \qquad z=(\phi,\psi,\zeta),\quad y=(r,w).
\]
Put $m=|\phi|+|\zeta|$, $n=p-P$ and
\[
 a=R\theta/v^2,\qquad b=R/v,\qquad c_q=q/\theta,\qquad H=C_v-b_0(\theta,q).
\]
As $P=p_m$ is constant, $vn=R\zeta-P\phi$ implies $n_x=-a\phi_x+b\zeta_x-nV_x/v$.
Subtracting \eqref{backsys} from \eqref{model}, we obtain
\begin{equation}\label{scalar}
\begin{cases}
 \phi_t-\psi_x=0,\\
 \psi_t-a\phi_x+b\zeta_x-w_x=F_2,\\
 H\zeta_t-c_q\zeta_x+p\psi_x+r_x=F_3,\\
 \tau_1r_t+vr+\kappa\zeta_x=F_4,\\
 \tau_2w_t+vw-\mu\psi_x=F_5,
\end{cases}
\end{equation}
where
\begin{equation}\label{sources}
\begin{aligned}
 F_2&=nV_x/v-\RRm,\\
 F_3&=-nU_x+\frac q{\kappa\theta}(vr+\phi\bar q)
      +\frac{vS^2-V\bar S^2}{\mu}+(b_0-\bar b_0)\Theta_t-\RRt,\\
 F_4&=-\phi\bar q-L_q,\\
 F_5&=-\phi\bar S-L_S.
\end{aligned}
\end{equation}
Indeed, $pu_x-PU_x=p\psi_x+nU_x$ and
\begin{align*}
 H\theta_t-H_B\Theta_t&=H\zeta_t-(b_0-\bar b_0)\Theta_t,\\
 c_q\theta_x+\frac{vq^2}{\kappa\theta}
 &=c_q\zeta_x+\frac{q}{\kappa\theta}(vr+\phi\bar q),\\
 vS^2-V\bar S^2&=vw^2+2v\bar S w+\phi\bar S^2 .
\end{align*}
The second identity uses $V\bar q=-\kappa\Theta_x$. We shall also use the exact relation
\begin{equation}\label{nx}
 n_x=-a\phi_x+b\zeta_x-\frac{nV_x}{v},\qquad a\phi_x-b\zeta_x+F_2=-n_x-\RRm .
\end{equation}
The initial value of the perturbation is
\begin{equation}\label{zinitial}
 Z_0:=(\phi,\psi,\zeta,r,w)|_{t=0}
 =(v_0-V(0),u_0-U(0),\theta_0-\Theta(0),q_0-\bar q(0),S_0-\bar S(0)).
\end{equation}

Let $z_0=(\phi,\psi,\zeta)(0)$ and $y_0=(r,w)(0)$. Define the
weighted initial energy
\[
 E_0=\|z_0\|_{H^2}^2+\|y_0\|_{H^1}^2
       +\tau_1\|r_0\|_{H^2}^2+\tau_2\|w_0\|_{H^2}^2 .
\]
By Lemma~\ref{matching}, the triangle inequality for the $L^2$ norm
and the derivatives of the macroscopic perturbation gives
\[
 \|z_0\|_{H^2}\le C\big(\|W_0-W_0^r\|_2+
              \|\partial_xW_0\|_{H^1}+\delta\big).
\]
The same lemma and $0<\tau_i\le1$ imply
\begin{align*}
 \|y_0\|_{H^1}&\le\|(q_0,S_0)\|_{H^1}+C\delta,\\
 \sqrt{\tau_1}\|r_0\|_{H^2}+\sqrt{\tau_2}\|w_0\|_{H^2}
 &\le\sqrt{\tau_1}\|q_0\|_{H^2}+\sqrt{\tau_2}\|S_0\|_{H^2}+C\delta.
\end{align*}
Consequently, by \eqref{Izero},
\begin{equation}\label{small}
 E_0^{1/2}\le C(I_0+\delta).
\end{equation}
For each fixed positive pair, $Z_0\in H^2$; however,
the unweighted $H^2$ norm of $Z_0$ is not assumed to be small.

\subsection{Local existence and continuation}\label{local}
For each fixed pair $\tau_1,\tau_2>0$, the standard local existence
theory for quasilinear symmetrizable hyperbolic systems yields a unique
strong solution to \eqref{scalar} with initial perturbation $Z_0\in H^2(\R)$,
provided that the initial full state belongs to a compact subset of the
admissible region $\{v>0,\theta>0,H>0\}$. More precisely,
\[
 Z\in C([0,T_0];H^2(\R))\cap C^1([0,T_0];H^1(\R))
\]
for some $T_0>0$. This is the standard local-existence step for the same
five-variable hyperbolized Navier--Stokes--Fourier system; see Hu, Yuan and
Zhang \cite{HYZ}, and Kato \cite{Kato} for the general local theory.
The solution can be continued beyond a finite time as long as its $H^2$
norm remains bounded and its full state stays in a compact subset of the
admissible region. The local existence time may depend both on the fixed
relaxation parameters and on the unweighted $H^2$ norm of $Z_0$.
No uniform local existence time is needed for the continuation argument.

\subsection{Uniform a priori estimate}
For $0\le t\le T$ put
\begin{equation}\label{energydefs}
\begin{aligned}
 E(t)&=\sup_{0\le\sigma\le t}
 \big(\|z\|_{H^2}^2+\tau_1\|r\|_{H^2}^2+\tau_2\|w\|_{H^2}^2\big)(\sigma),\\
 M(t)&=\sup_{0\le\sigma\le t}\|y(\sigma)\|_{H^1}^2,\\
 Y(t)&=\int_0^t\|y\|_{H^2}^2\,d\sigma,\\
 D(t)&=Y(t)+\int_0^t\|z_x\|_{H^1}^2\,d\sigma,\\
 G(t)&=\int_0^t\|\omega z\|_2^2\,d\sigma .
\end{aligned}
\end{equation}
In particular, $E(0)+M(0)=E_0$. Thus \eqref{small} supplies precisely
the initial smallness required in the following bootstrap argument.
\begin{prop}\label{priorprop}
There are $\varepsilon,\delta_0,C>0$, independent of $T$ and $0<\tau_1,\tau_2\le1$, such that if $\delta\le\delta_0$ and
\begin{equation}\label{bootstrap}
 \delta+\sqrt{E(T)}+\sqrt{M(T)}\le \varepsilon,
\end{equation}
then the solution given by the local existence result in Section~\ref{local} satisfies
\begin{equation}\label{aprioribound}
 E(T)+M(T)+D(T)+G(T)\le C(I_0^2+\delta^2).
\end{equation}
\end{prop}

\section{Uniform energy estimates}\label{apriori}
All constants in this section are independent of $\tau_1,\tau_2$ and $T$. When restricting the bootstrap parameter $\varepsilon$, we use coefficient bounds on a fixed compact neighborhood of $X_*$ chosen in advance. We suppress the argument $T$ in \eqref{energydefs} and write $\iint=\int_0^T\int_\R\,dx\,dt$. By \eqref{bootstrap}, for every $t\in[0,T]$,
\begin{equation}\label{weightedsmallness}
 \|z\|_{H^2}+\|y\|_{H^1}
 +\sqrt{\tau_1}\|r\|_{H^2}+\sqrt{\tau_2}\|w\|_{H^2}
 \le C\varepsilon .
\end{equation}
Adding the profile bounds gives the analogous small bounds for
$\|(q,S)\|_{H^1}$, $\sqrt{\tau_1}\|q\|_{H^2}$ and
$\sqrt{\tau_2}\|S\|_{H^2}$. No unweighted $H^2$ smallness of
$r$ or $w$ is asserted. By Sobolev's inequality,
\begin{equation}\label{smallbounds}
\begin{aligned}
 \|z\|_\infty+\|z_x\|_\infty+\|y\|_\infty&\le C\varepsilon,\\
 \sqrt{\tau_1}\|r_x\|_\infty+\sqrt{\tau_2}\|w_x\|_\infty&\le C\varepsilon,\\
 c\le v,\theta,V,\Theta&\le C,\qquad H,H_B\ge C_v/2 .
\end{aligned}
\end{equation}
At each time $t$ define
\[
 \begin{aligned}
 d_1(t)&=\|z_x(t)\|_{H^1}+\|y(t)\|_{H^2},\\
 b_1(t)&=\|Km(t)\|_2+\|\Lcal(t)\|_{H^2}.
 \end{aligned}
\]
In particular,
\begin{equation}\label{budget}
\begin{aligned}
 \Kcal&=\iint K^2m^2\le C\delta^2G,\\
 \int_0^T d_1^2\,dt&\le CD,\\
 \int_0^T b_1^2\,dt&\le C(\Kcal+R_2).
\end{aligned}
\end{equation}
In general $d_1(t)$ need not be small. In particular
$\|r_x\|_\infty+\|w_x\|_\infty\le Cd_1(t)$, but these norms
are not assumed to be uniformly small. All occurrences of unweighted
highest-order relaxing derivatives in the estimates below are
controlled by the square integral of $d_1$. Set
\[
 N(E)=I_0^2+\delta^2+R_2+E^{1/3}R_{4/3}.
\]
For $0<\eta\le1$ we have
\begin{equation}\label{pair}
\begin{aligned}
 \iint|\Lcal||z|&\le CE^{1/4}\int_0^T\|\Lcal\|_1\|z_x\|_2^{1/2}\,dt\\
 &\le\eta D+C_\eta E^{1/3}R_{4/3}.
\end{aligned}
\end{equation}
Here and below $C_\eta$ may depend on $\eta$ but is independent of the relaxation times.

\subsection{Lower order estimates for the heat flux and stress}
\begin{lemma}\label{recovery}
One has
\begin{equation}\label{Mbound}
 M\le C(\|y(0)\|_{H^1}^2+E+\delta^2).
\end{equation}
\end{lemma}
\begin{proof}
For either of the pairs $(f,\tau)=(r,\tau_1),(w,\tau_2)$ write $\tau f_t+vf=L$, where
\[
 \begin{aligned}
 L_r&=-\kappa\zeta_x-\phi\bar q-L_q,\\
 L_w&=\mu\psi_x-\phi\bar S-L_S.
 \end{aligned}
\]
By \eqref{weightbound} and Lemma~\ref{reslemma}, $\|L\|_{H^1}^2\le C(E+\delta^2)$. Testing the equation and its first derivative against $f$ and $f_x$ gives
\[
 \frac{\tau}{2}\frac d{dt}\|f\|_{H^1}^2+\int v(f^2+f_x^2)
 =\int(Lf+L_xf_x-v_xff_x).
\]
As $\|v_x\|_\infty\le C\varepsilon$, the last product is absorbed. Consequently
\[
 \|f(t)\|_{H^1}^2\le e^{-ct/\tau}\|f(0)\|_{H^1}^2
 +\frac{C}{\tau}\int_0^t e^{-c(t-\sigma)/\tau}(E+\delta^2)\,d\sigma .
\]
The normalized kernel $\tau^{-1}e^{-c(t-\sigma)/\tau}$ has integral $(1-e^{-ct/\tau})/c\le1/c$ for either value of $\tau$.
The only unweighted initial norm entering this estimate is
$\|f(0)\|_{H^1}$, which is controlled by \eqref{small}.
\end{proof}

\subsection{Derivatives of the source terms}
The next estimates are obtained before differentiating in time. This order avoids using any bound on $q_t$ or $S_t$.
\begin{lemma}\label{sourcelem}
For the functions in \eqref{sources},
\begin{equation}\label{src}
 \sum_{i=2}^5\|F_i\|_{H^2}\le C\varepsilon\,d_1+Cb_1 .
\end{equation}
\end{lemma}
\begin{proof}
We give the expansions since the zero order factors $\phi$ and $\zeta$ cannot in general be integrated in time without a weight. Denote by $A$ a smooth function of $v,\theta,V,\Theta$ with bounded derivatives on the admissible set. By the chain rule,
\begin{equation}\label{chain}
 |A_x|\le C(K+|z_x|),\qquad
 |A_{xx}|\le C(K+|z_{xx}|+|z_x|^2).
\end{equation}
In particular $\|A_x\|_\infty+\|A_{xx}\|_2\le C\varepsilon$, since $\|K\|_2\le C\delta$. A background factor $B$ below satisfies
\[
 |B|+|B_x|+|B_{xx}|\le CK.
\]
This also holds for $\Theta_t$ by \eqref{gauss}, decreasing $\alpha$ in the definition of the weight if necessary. For $C_1=AB$ one has
\[
\begin{aligned}
 (C_1)_x&=A_xB+AB_x,\\
 (C_1)_{xx}&=A_{xx}B+2A_xB_x+AB_{xx},\\
 |C_1|+|(C_1)_x|&\le CK,\\
 |(C_1)_{xx}|&\le CK(1+|z_{xx}|).
\end{aligned}
\]
For $f=\phi,\zeta,r,w$ use
\[
 \begin{aligned}
 (C_1 f)_x&=(C_1)_xf+C_1f_x,\\
 (C_1 f)_{xx}&=(C_1)_{xx}f+2(C_1)_xf_x+C_1 f_{xx}.
 \end{aligned}
\]
The first term of the second line is bounded in $L^2$ by $C\|Kf\|_2+C\varepsilon^2d_1$. All terms containing $f_x$ or $f_{xx}$ are bounded by $C\varepsilon\,d_1$. Thus
\begin{equation}\label{linearproduct}
 \|AB f\|_{H^2}\le C\varepsilon\,d_1+C\|Kf\|_2.
\end{equation}
For $r,w$ the last term is at most $C\varepsilon\,d_1$. For $\phi,\zeta$ it is bounded by $Cb_1$. Since $n=(R\zeta-P\phi)/v$, this proves \eqref{src} for $F_2,F_4,F_5$ and for $-nU_x$.

To treat $F_3$ write
\begin{align*}
 F_3={}&-nU_x+\frac{v}{\kappa\theta}r^2
   +\frac{v\bar q}{\kappa\theta}r
   +\frac{\bar q}{\kappa\theta}\phi r
   +\frac{\bar q^2}{\kappa\theta}\phi\\
 &+\frac v\mu w^2+\frac{2v\bar S}{\mu}w+\frac{\bar S^2}{\mu}\phi\\
 &+\frac{\tau_1\Theta_t}{2\kappa\theta^2}r^2
   +\frac{\tau_1\Theta_t\bar q}{\kappa\theta^2}r
   -\frac{\tau_1\Theta_t\bar q^2(\theta+\Theta)}{2\kappa\theta^2\Theta^2}\zeta
   -\RRt .
\end{align*}
All terms linear in a perturbation are covered by \eqref{linearproduct}. For $f=r,w$ and $A_1=v/(\kappa\theta),v/\mu$ or $\tau_1\Theta_t/(2\kappa\theta^2)$,
\[
 \begin{aligned}
 (A_1 f^2)_x&=(A_1)_xf^2+2A_1ff_x,\\
 (A_1 f^2)_{xx}&=(A_1)_{xx}f^2+4(A_1)_xff_x
                    +2A_1f_x^2+2A_1ff_{xx}.
 \end{aligned}
\]
Here $\|(A_1)_{xx}\|_2+\|(A_1)_x\|_\infty\le C\varepsilon$. In particular,
\[
\begin{aligned}
 \|(A_1)_{xx}f^2\|_2&\le C\varepsilon\|f\|_\infty^2\le C\varepsilon^2d_1,\\
 \|(A_1)_xff_x\|_2+\|A_1ff_{xx}\|_2&\le C\varepsilon\,d_1,\\
 \|A_1 f_x^2\|_2&\le C\|f_x\|_2\|f_x\|_\infty
                  \le C\|f\|_{H^1}\|f\|_{H^2}\le C\varepsilon\,d_1 .
\end{aligned}
\]
In the last estimate the small factor is the unweighted $H^1$
norm from \eqref{weightedsmallness}; the unweighted $H^2$ factor
may be large at individual times and is retained in $d_1$.
In particular, the terms $r_x^2$, $w_x^2$, $rr_{xx}$ and $ww_{xx}$
all belong to $L^2(0,T;L^2)$ with norms bounded by
$C\varepsilon D^{1/2}$ by \eqref{budget}.
The terms of orders zero and one are bounded by
$C\|f\|_\infty\|f\|_{H^1}$. Finally, for $C_1=\bar q/(\kappa\theta)$,
\begin{align*}
 (C_1\phi r)_x&=(C_1)_x\phi r+C_1\phi_xr+C_1\phi r_x,\\
 (C_1\phi r)_{xx}&=(C_1)_{xx}\phi r
       +2(C_1)_x(\phi_xr+\phi r_x)\\
 &\quad+C_1(\phi_{xx}r+2\phi_xr_x+\phi r_{xx}).
\end{align*}
Here the second derivative of the coefficient involves the temperature. Indeed,
\[
 \kappa(C_1)_{xx}=\frac{\bar q_{xx}}{\theta}
 -\frac{2\bar q_x\theta_x}{\theta^2}
 -\frac{\bar q(\Theta_{xx}+\zeta_{xx})}{\theta^2}
 +\frac{2\bar q\theta_x^2}{\theta^3}.
\]
Consequently,
\[
 \|(C_1)_{xx}\phi r\|_2
 \le C\|K\|_\infty
 \big(\|\phi\|_\infty\|r\|_2+\|\phi r\|_\infty\|\zeta_{xx}\|_2\big)
 \le C\varepsilon^2d_1 .
\]
The separate term $C_1\phi_{xx}r$ is bounded in $L^2$ by
$C\|K\|_\infty\|r\|_\infty\|\phi_{xx}\|_2\le C\varepsilon^2d_1$.
For instance,
\[
 \|C_1\phi_x r_x\|_2+\|C_1\phi r_{xx}\|_2
 \le C\|K\|_\infty(\|\phi_x\|_\infty\|r_x\|_2+\|\phi\|_\infty\|r_{xx}\|_2).
\]
The other terms are bounded by $C\varepsilon\,d_1$ using \eqref{smallbounds}. The residual contributes $\|\RRt\|_{H^2}$. This proves the lemma.
\end{proof}

\subsection{Time derivatives of the macroscopic variables}
\begin{lemma}\label{timelem}
Under \eqref{bootstrap},
\begin{equation}\label{time}
 \|z_t\|_{H^1}\le C(d_1+b_1),\qquad
 \int_0^T\|z_t\|_{H^1}^2dt\le C(D+\Kcal+R_2).
\end{equation}
\end{lemma}
\begin{proof}
The first two equations in \eqref{scalar}, \eqref{chain} and \eqref{src} give the assertion for $\phi_t,\psi_t$. We record
\begin{align}
 H_x&=-\frac{\tau_1qq_x}{\kappa\theta^2}
             +\frac{\tau_1q^2\theta_x}{\kappa\theta^3},\label{Hx}\\
 H_{xx}&=\frac{\tau_1}{\kappa}\left[
 -\frac{q_x^2+qq_{xx}}{\theta^2}
 +\frac{4qq_x\theta_x+q^2\theta_{xx}}{\theta^3}
 -\frac{3q^2\theta_x^2}{\theta^4}\right].\label{Hxx}
\end{align}
By \eqref{smallbounds} and the profile bounds,
\[
 \begin{aligned}
 \|q\|_\infty+\|q_x\|_2
   +\sqrt{\tau_1}(\|q_x\|_\infty+\|q_{xx}\|_2)&\le C\varepsilon,\\
 \tau_1\|q_x^2\|_2
 &\le\sqrt{\tau_1}\|q_x\|_2
       \big(\sqrt{\tau_1}\|q_x\|_\infty\big)
 \le C\varepsilon^2,\\
 \tau_1\|qq_{xx}\|_2
 &\le\sqrt{\tau_1}\|q\|_\infty
        \big(\sqrt{\tau_1}\|q_{xx}\|_2\big)
 \le C\varepsilon^2 .
 \end{aligned}
\]
Moreover, using $\|\theta_x\|_\infty+\|\theta_{xx}\|_2\le C\varepsilon$,
\begin{align*}
 \tau_1\|qq_x\theta_x\|_2
 &\le\tau_1\|q\|_\infty\|q_x\|_2\|\theta_x\|_\infty
 \le C\varepsilon^3,\\
 \tau_1\|q^2\theta_{xx}\|_2+\tau_1\|q^2\theta_x^2\|_2
 &\le\tau_1\|q\|_\infty^2
 (\|\theta_{xx}\|_2+\|\theta_x\|_\infty\|\theta_x\|_2)
 \le C\varepsilon^3 .
\end{align*}
Similarly, $\tau_1\|qq_x\|_\infty\le
\sqrt{\tau_1}\|q\|_\infty(\sqrt{\tau_1}\|q_x\|_\infty)
\le C\varepsilon^2$. These estimates contain no inverse relaxation
factor. Hence
\begin{equation}\label{Hbounds}
 \|H_x\|_\infty+\|H_{xx}\|_2\le C\varepsilon^2 .
\end{equation}
The third equation first gives $\|\zeta_t\|_2\le C(d_1+b_1)$. Differentiation gives
\begin{align*}
 H\zeta_{xt}={}&c_q\zeta_{xx}+(c_q)_x\zeta_x-p\psi_{xx}-p_x\psi_x\\
 &-r_{xx}+(F_3)_x-H_x\zeta_t.
\end{align*}
Since
\[
 \|(c_q)_x\zeta_x\|_2
 \le C\|r_x\|_2\|\zeta_x\|_\infty
 +C(\|\bar q_x\|_\infty+\|q\theta_x\|_\infty)\|\zeta_x\|_2\le C\varepsilon\,d_1,
\]
\eqref{src} and \eqref{Hbounds} prove the pointwise bound. Integration gives \eqref{time}.
\end{proof}
In particular,
\begin{equation}\label{thetatinf}
 \|\zeta_t\|_\infty\le C(d_1+b_1),\qquad
 \|\theta_t\|_\infty\le C(\varepsilon+d_1+b_1).
\end{equation}
We will repeatedly use the following consequence of \eqref{budget}. If
$\sup_{t\le T}\|f\|_2\le C\varepsilon$ and $\int_0^T\|f\|_2^2\,dt\le CD$, then
\begin{equation}\label{weightedtime}
 \int_0^T(\varepsilon+d_1+b_1)\|f\|_2^2dt
 \le C\varepsilon D+C\varepsilon\int_0^T(d_1+b_1)\|f\|_2dt
 \le C\varepsilon(D+\Kcal+R_2).
\end{equation}
\subsection{\texorpdfstring{$L^2$}{L2} estimates}
Let $\Phi(z)=z-1-\ln z$, $l=v/V$, and $k=\theta/\Theta$. The relative energy used here is
\[
\mathcal H_0=R\Theta\Phi(l)+C_v\Theta\Phi(k)+\tfrac12\psi^2+\frac{\tau_1{r}^2}{2\kappa\theta}+\frac{\tau_2{w}^2}{2\mu}.
\]
Taylor's formula gives $\mathcal H_0\asymp |z|^2+\tau_1r^2+\tau_2w^2$ uniformly. In particular,
$\int\mathcal H_0(0,x)\,dx\le CE_0\le C(I_0^2+\delta^2)$
by \eqref{small}.
\begin{lemma}\label{lowlem}
For $0<\eta\le1$,
\begin{equation}\label{low}
\begin{aligned}
 &\sup_{t\le T}(\|z\|_2^2+\tau_1\|r\|_2^2+\tau_2\|w\|_2^2)+c\iint|y|^2\\
 &\qquad\le C_\eta N(E)+C(\varepsilon+\eta)D+C_\eta\Kcal+C\delta G .
\end{aligned}
\end{equation}
The coefficients $c$ and $C$ multiplying the dissipation are independent of $\eta$.
\end{lemma}
\begin{proof}
\textit{Step 1. The relative entropy identity.}
We multiply the five equations of \eqref{scalar}, in order, by
\[
 \left(R\Theta\left(\frac1V-\frac1v\right),\,\psi,\,
 \frac{{\zeta}}{\theta},\,
 \frac{r}{\kappa\theta},\,\frac{w}{\mu}\right).
\]
For the first and third equations we use
\[
\partial_t[R\Theta\Phi(l)]=R\Theta(1/V-1/v)\phi_t-\frac{P\phi^2}{vV}V_t+R\Theta_t\Phi(l).
\]
\[
\partial_t[C_v\Theta\Phi(k)]=C_v({\zeta}/\theta){\zeta}_t-C_v\Theta_t\Phi(1/k).
\]
The last two equations give
\begin{align*}
 \frac d{dt}\int\frac{\tau_1{r}^2}{2\kappa\theta}
       +\int\frac{v{r}^2}{\kappa\theta}
 ={}&-\int {r}{\zeta}_x/\theta-\int\frac{\tau_1{r}^2\theta_t}{2\kappa\theta^2}\\
    &-\int\frac{{r}(\phi\bar q+L_q)}{\kappa\theta}.
\end{align*}
\[
\frac{d}{dt}\int\frac{\tau_2{w}^2}{2\mu}+\int\frac{v{w}^2}{\mu}=\int {w}\psi_x-\int\frac{{w}(\phi\bar S+L_S)}\mu.
\]
In the momentum equation we combine $F_2$ with the pressure terms before estimating them. By \eqref{nx},
\[
 \int\psi(a\phi_x-b\zeta_x+F_2)=\int n\psi_x-\int\psi\RRm.
\]
Thus
\[
 \frac12\frac{d}{dt}\int\psi^2=\int(n-{w})\psi_x-\int\psi\RRm .
\]
For the third equation of \eqref{scalar} we keep the term $-nU_x$ in the profile contribution. More precisely,
\begin{align*}
 C_v\frac{\zeta}{\theta}\zeta_t
 &=-\frac{\zeta}{\theta}(p\psi_x+r_x+nU_x)
   +\frac{\zeta}{\theta}(\mathcal T-\RRt),\\
 \mathcal T&=F_3+nU_x+\RRt+c_q\zeta_x+b_0\zeta_t\\
 &=c_q\zeta_x+\frac{q}{\kappa\theta}(vr+\phi\bar q)
 +\frac{vS^2-V\bar S^2}{\mu}
 +(b_0-\bar b_0)\Theta_t+b_0\zeta_t .
\end{align*}
Here $b_0\zeta_t$ comes from $C_v-H$. No time derivative of $q$ is required in this step.
Noticing that
\[
 R\Theta(1/V-1/v)+n-p{\zeta}/\theta=0,
\]
\[
-\int({\zeta}/\theta){r}_x-\int({r}/\theta){\zeta}_x=-\int {r}{\zeta}\theta_x/\theta^2,
\]
and integrating by parts over $\R$, we obtain
\begin{equation}\label{lowid}
\begin{aligned}
\frac{d}{dt}\int\mathcal H_0+\int\left(\frac{v{r}^2}{\kappa\theta}+\frac{v{w}^2}{\mu}+\mathcal Q\right)
={}&-\int\frac{{r}{\zeta}\theta_x}{\theta^2}-\int\frac{\tau_1 {r}^2\theta_t}{2\kappa\theta^2}\\
&+\int\frac{\zeta}\theta(\mathcal T-\RRt)-\int\psi\RRm\\
&-\int\left[\frac{{r}(\phi\bar q+L_q)}{\kappa\theta}+\frac{{w}(\phi\bar S+L_S)}\mu\right],
\end{aligned}
\end{equation}
where
\[
\mathcal Q=-R\Theta_t\Phi(l)+C_v\Theta_t\Phi(1/k)+\frac{P\phi^2}{vV}V_t+n\frac{\zeta}\theta U_x.
\]

\noindent\textit{Step 2. The contribution of the profile.}
By \eqref{contactid}, $R\Theta_t=p_m U_x$ and $V_t=U_x$. Consequently
\[
 \mathcal Q=U_x\left[
 \frac{p_m\phi^2}{vV}-p_m\Phi(l)+\frac{p_m}{\gamma-1}\Phi(1/k)
 +n\frac{{\zeta}}{\theta}\right].
\]
Here the factor $U_x$ may change sign. By $n=p_m(k/l-1)$ and Taylor's formula,
\[
 \Phi(l)+\Phi(1/k)+\frac{\phi^2}{vV}
 +\left|\left(\frac{k}{l}-1\right)\left(1-\frac1k\right)\right|
 \le C\big((l-1)^2+(k-1)^2\big)\le Cm^2 .
\]
Using $|U_x|\le C\delta\omega^2$ from \eqref{weightbound}, we get
\[
\begin{aligned}
|\mathcal Q|&\le C\delta\omega^2m^2,\\
\int_0^T\!\!\int|\mathcal Q|&\le C\delta G .
\end{aligned}
\]

\noindent\textit{Step 3. Estimates of the error terms.}
Denote the five integrals on the right of \eqref{lowid} by $I_1,\ldots,I_5$ in order. In particular, the background derivative in $I_1$ is paired with $m$ before applying Young's inequality,
\[
 C\iint K|r|m\le\eta\iint r^2+C_\eta\Kcal .
\]
Using $\theta_x=\zeta_x+\Theta_x$, \eqref{weightedtime} with $f=\sqrt{\tau_1}r$, and \eqref{pair}, respectively, we find
\begin{align*}
 \int_0^T|I_1|dt&\le C\varepsilon\iint |r\zeta_x|+C\iint K|r|m
 \le C(\varepsilon+\eta)D+C_\eta\Kcal,\\
 \int_0^T|I_2|dt&\le C\int_0^T\tau_1\|r\|_2^2\|\theta_t\|_\infty dt
 \le C\varepsilon(D+\Kcal+R_2),\\
 \int_0^T|I_4|dt&\le\eta D+C_\eta E^{1/3}R_{4/3},\\
 \int_0^T|I_5|dt&\le C\iint |y|(Km+|\Lcal|)
 \le\eta D+C_\eta(\Kcal+R_2).
\end{align*}
For $I_3$ we use the expansion of $\mathcal T$ above and the identity
\begin{equation}\label{bdiff}
 b_0-\bar b_0=\frac{\tau_1}{2\kappa}
 \left[\frac{r^2+2\bar q r}{\theta^2}
 -\frac{\bar q^2(\theta+\Theta)\zeta}{\theta^2\Theta^2}\right].
\end{equation}
Using \eqref{sources}, \eqref{bdiff} and $|\bar q|+|\bar S|+|\Theta_t|\le K$, we obtain
\[
 |\mathcal T|\le C\big((|r|+K)|\zeta_x|+|y|^2+K|y|+K^2m
                  +\tau_1(r^2+K^2)|\zeta_t|\big).
\]
For the products with $m$ we have
\begin{align*}
 \iint m(|r|+K)|\zeta_x|&\le C\varepsilon D+\eta D+C_\eta\Kcal,\\
 \iint m(|y|^2+K|y|+K^2m)&\le C\varepsilon Y+\eta Y+C_\eta\Kcal,\\
 \tau_1\iint mr^2|\zeta_t|&\le C\varepsilon^2\iint |r\zeta_t|\le C\varepsilon^2(D+\Kcal+R_2),\\
 \tau_1\iint K^2m|\zeta_t|&\le\eta\iint|\zeta_t|^2+C_\eta\iint K^4m^2
 \le C\eta D+C_\eta(\Kcal+R_2).
\end{align*}
Applying \eqref{pair} to $\RRt$ gives
\[
 \int_0^T|I_3|dt\le C(\varepsilon+\eta)D+C_\eta(\Kcal+N(E)).
\]
Integrate \eqref{lowid} from $0$ to $t$. Taking the supremum for the energy and retaining the time integral of the dissipation at $t=T$ separately gives \eqref{low}.
\end{proof}

\subsection{Gaussian weighted estimates}
It remains to control the term $\delta G$ in \eqref{low}. We use the entropy and pressure differences
\[
 \begin{aligned}
 h&=C_v\ln(\theta/\Theta)+R\ln(v/V),\\
 n&=p-P.
 \end{aligned}
\]
The entropy equation will be tested against $h$ times the square of a primitive of $\omega$. For the pressure and momentum equations we use a primitive of $\omega^2$. Set
\[
 \begin{aligned}
 G_h&=\iint\omega^2h^2,\\
 G_p&=\iint\omega^2(n^2+\psi^2).
 \end{aligned}
\]
\begin{lemma}[Entropy estimate]\label{entropyestimate}
Under \eqref{bootstrap}, $G_h\le C(D+\Kcal+N(E))$.
\end{lemma}
\begin{proof}
Let $j=q/\theta-\bar q/\Theta$.
We derive the entropy balance directly from \eqref{scalar}--\eqref{sources}. Since $v_t=V_t+\psi_x=u_x$, we have
\begin{align*}
 H\theta_t+pu_x+q_x
 &=H\Theta_t+pU_x+\bar q_x+c_q\zeta_x+F_3\\
 &=H_B\Theta_t+PU_x+\bar q_x-\RRt
   +c_q\zeta_x+\frac{q(vr+\phi\bar q)}{\kappa\theta}
   +\frac{vS^2-V\bar S^2}{\mu}\\
 &=c_q\theta_x+\frac{vq^2}{\kappa\theta}+\frac{vS^2}{\mu}.
\end{align*}
In the last line we used \eqref{backsys} and $V\bar q=-\kappa\Theta_x$.
Dividing by $\theta$ and using $p/\theta=R/v$ gives
\[
(C_v\ln\theta+R\ln v)_t=-(q/\theta)_x+vq^2/(\kappa\theta^2)+vS^2/(\mu\theta)+b_0\theta_t/\theta.
\]
For the profile, the same calculation using \eqref{backsys} gives
\[
 (C_v\ln\Theta+R\ln V)_t
 =-(\bar q/\Theta)_x+\frac{V\bar q^2}{\kappa\Theta^2}
 +\frac{V\bar S^2}{\mu\Theta}+\frac{\bar b_0\Theta_t+\RRt}{\Theta}.
\]
In particular the last two stress contributions cancel by the formula for $\RRt$.
Subtracting this equation gives
\begin{equation}\label{entropyh}
 h_t=-j_x+B_s-\RRt/\Theta .
\end{equation}
Write $B_s=B_{s1}+B_{s2}+B_{s3}$. The three differences are
\begin{align*}
 \kappa B_{s1}&=\frac v{\theta^2}(r^2+2\bar q r)
    +\frac{\phi\bar q^2}{\theta^2}
    -\frac{V\bar q^2(\theta+\Theta)\zeta}{\theta^2\Theta^2},\\
 \mu B_{s2}&=\frac v\theta(w^2+2\bar S w)+\frac{\phi\bar S^2}\theta
          -\frac{V\bar S^2\zeta}{\theta\Theta},\\
 B_{s3}&=\frac{\tau_1}{2\kappa}\left\{
 \frac{q^2\zeta_t}{\theta^3}+
 \frac{(r^2+2\bar q r)\Theta_t}{\theta^3}
 -\frac{\bar q^2(\theta^2+\theta\Theta+\Theta^2)\Theta_t\zeta}{\theta^3\Theta^3}\right\}.
\end{align*}
Since $|\Theta_t|+|\bar q|\le CK$, $q^2\le 2(r^2+K^2)$ and
$|\theta^{-3}-\Theta^{-3}|\le C|\zeta|$, we have
\[
 |B_{s3}|\le C\tau_1\big[(r^2+K^2)|\zeta_t|+Kr^2+K^2|r|+K^3|\zeta|\big].
\]
Hence, by $K\le C\delta$,
\[
 |B_s|\le C\big[|y|^2+K|y|+K^2m+\tau_1(r^2+K^2)|\zeta_t|\big].
\]
Since $|h|\le Cm$ and
\[
 \begin{aligned}
 j&=\frac r\theta-\frac{\bar q\zeta}{\theta\Theta},\\
 h_x&=\frac{C_v\zeta_x}{\theta}+\frac{R\phi_x}{v}
    -\frac{C_v\Theta_x\zeta}{\theta\Theta}-\frac{RV_x\phi}{vV},
 \end{aligned}
\]
we obtain
\[
 \iint(j^2+h_x^2)\le C(D+\Kcal).
\]
Let $g(t,x)=\int_{-\infty}^x\omega(t,z)\,dz$. Then
\[
 \begin{aligned}
 g_x&=\omega,\\
 4\alpha g_t&=\omega_x,\\
 \|g(t)\|_\infty&=\sqrt{\pi/\alpha}.
 \end{aligned}
\]
Integrating by parts, we obtain
\[
\frac{d}{dt}\int h^2g^2=2\int h_thg^2-\frac1\alpha\int hh_xg\omega-\frac1{2\alpha}\int h^2\omega^2.
\]
Integrating in time, we have
\begin{align*}
 G_h&=2\alpha\int h^2(0)g^2(0)-2\alpha\int h^2(T)g^2(T)
 +4\alpha\iint h_thg^2-2\iint hh_xg\omega\\
 &\le 2\pi\|h(0)\|_2^2+4\alpha\iint h_thg^2+\tfrac12G_h+(2\pi/\alpha)\iint h_x^2.
\end{align*}
Therefore,
\begin{equation}\label{heatidentity}
G_h\le4\pi\norm{h(0)}_2^2+(4\pi/\alpha)\iint h_x^2+8\alpha\iint h_thg^2.
\end{equation}
By \eqref{entropyh},
\begin{align*}
 \iint h_thg^2&=\iint jh_xg^2+2\iint jhg\omega+\iint B_shg^2-\iint\RRt hg^2/\Theta
 =:\sum_{i=1}^4 J_i.
\end{align*}
Using \eqref{pair} with parameter $1$ for $J_4$, we obtain, for any $\beta_h>0$,
\begin{align*}
 |J_1|&\le C\iint(j^2+h_x^2)\le C(D+\Kcal),\\
 |J_2|&\le\beta_hG_h+C_{\beta_h}(D+\Kcal),\\
 |J_4|&\le C\iint|\Lcal||z|\le C(D+E^{1/3}R_{4/3}).
\end{align*}
For $J_3$ the individual estimates from \eqref{time} are
\begin{align*}
 \iint m|y|^2&\le C\varepsilon Y,\\
 \iint Km|y|&\le C(\Kcal+Y),\\
 \iint K^2m^2&=\Kcal,\\
 \tau_1\iint mr^2|\zeta_t|&\le C\varepsilon^2\iint|r\zeta_t|\le C\varepsilon^2(D+\Kcal+R_2),\\
 \tau_1\iint K^2m|\zeta_t|&\le C\Kcal+C\delta^2\iint\zeta_t^2
       \le C\Kcal+C\delta^2(D+\Kcal+R_2).
\end{align*}
For the last two products we used
\[
 \|mr\|_\infty\le C\varepsilon^2,\qquad
 \|K^2m\|_2\le C\delta\|Km\|_2 .
\]
Thus the background heat flux need never be squared and integrated alone in space-time.
Hence $|J_3|\le C(D+\Kcal+R_2)$. Taking $\beta_h=1/(32\alpha)$ in \eqref{heatidentity} and using \eqref{small}, we conclude that
\begin{equation}\label{Gh}
 G_h\le C(D+\Kcal+N(E)).
\end{equation}
\end{proof}
\begin{lemma}[Pressure and velocity estimate]\label{acousticestimate}
Under \eqref{bootstrap}, $G_p\le C(E+D+\Kcal+N(E))+C\delta G$.
\end{lemma}
\begin{proof}
Set
\[
\begin{aligned}
d_X&=R/(vH),\\
a_X&=p/v+d_Xp\ge a_0>0,\\
T_X&=vq^2/(\kappa\theta)+vS^2/\mu.
\end{aligned}
\]
The subscript $B$ denotes evaluation at $\B$. Using the first and third equations of \eqref{scalar} in the derivative of $p-P$ gives
\[
 n_t=-\frac pv(\psi_x+U_x)+\frac Rv\Theta_t
 +d_X(c_q\zeta_x-p\psi_x-r_x+F_3)-P_t .
\]
Substitute $F_3$ from \eqref{sources}. By the temperature balance derived in Lemma~\ref{entropyestimate} and the corresponding profile identity, the two pressure derivatives are
\begin{align*}
 p_t&=-a_Xu_x-d_X q_x+d_X(q/\theta)\theta_x+d_XT_X,\\
 P_t&=-a_BU_x-d_B\bar q_x+d_B(\bar q/\Theta)\Theta_x+d_BT_B+d_B\RRt.
\end{align*}
Here $P_t=0$. Consequently,
\begin{equation}\label{npde}
\begin{aligned}
n_t&=-a_X\psi_x-d_X{r}_x+d_X(q/\theta){\zeta}_x+B_n,\\
B_n&=-(a_X-a_B)U_x-(d_X-d_B)\bar q_x\\
&\quad+(d_Xq/\theta-d_B\bar q/\Theta)\Theta_x+d_XT_X-d_BT_B-d_B\RRt.
\end{aligned}
\end{equation}
For the first three terms in $B_n$ use
\begin{align*}
 d_X-d_B&=-\frac{R\phi}{vVH}+\frac{R(b_0-\bar b_0)}{VHH_B},\\
 a_X-a_B&=n/v-P\phi/(vV)+d_X n+P(d_X-d_B),\\
 d_Xq/\theta-d_B\bar q/\Theta
 &=d_Xr/\theta-d_X\bar q\zeta/(\theta\Theta)+(d_X-d_B)\bar q/\Theta .
\end{align*}
Together with \eqref{bdiff}, these imply
\begin{align*}
 |(a_X-a_B)U_x|+|(d_X-d_B)\bar q_x|
 &\le CK(m+r^2+K|r|),\\
 |(d_Xq/\theta-d_B\bar q/\Theta)\Theta_x|
 &\le CK(|r|+Km+Kr^2).
\end{align*}
For the next difference write
\begin{align*}
 d_XT_X-d_BT_B&=d_X(T_X-T_B)+(d_X-d_B)T_B,\\
 T_X-T_B&=\frac{v(r^2+2\bar q r)}{\kappa\theta}
      +\frac{\phi\bar q^2}{\kappa\theta}
      -\frac{V\bar q^2\zeta}{\kappa\theta\Theta}\\
 &\quad+\frac{v(w^2+2\bar S w)+\phi\bar S^2}{\mu}.
\end{align*}
The terms involving $T_X-T_B$ are thus bounded by $C(|y|^2+K|y|+K^2m)$. Since $|T_B|\le CK^2$ and $|d_B\RRt|\le C|\Lcal|$, we obtain
\[
\begin{aligned}
|B_n|&\le C(Km+K|y|+|y|^2+|\Lcal|),\\
|n_x|&\le C(|z_x|+Km).
\end{aligned}
\]
Let
\[
f_1(t,x)=\int_{-\infty}^x\omega^2(t,z)\,dz=s^{-1/2}\int_{-\infty}^{x/\sqrt{s}}e^{-2\alpha z^2}\,dz.
\]
Then $(f_1)_x=\omega^2$, $\|f_1\|_\infty\le Cs^{-1/2}$, $\|(f_1)_t\|_\infty\le Cs^{-3/2}$. Thus, by \eqref{weightbound},
\begin{equation}\label{f1}
\begin{aligned}
|f_1|K&\le C\delta\omega^2,\\
|f_1|^2K^2&\le C\delta^2\omega^2 .
\end{aligned}
\end{equation}
Test \eqref{npde} by $f_1\psi$ and the second row of \eqref{scalar} by $f_1n$. By \eqref{nx}, the pressure contribution is
\[
 \int f_1n(a\phi_x-b\zeta_x+F_2)
 =\tfrac12\int\omega^2n^2-\int f_1n\RRm .
\]
Adding the two identities and differentiating the weight, we obtain
\[
\begin{aligned}
\frac{d}{dt}\int f_1n\psi={}&\tfrac12\int\omega^2(a_X\psi^2+n^2)+\int(f_1)_tn\psi+\tfrac12\int f_1(a_X)_x\psi^2\\
&-\int f_1d_X\psi r_x+\int f_1n w_x+\int f_1d_X(q/\theta)\psi\zeta_x\\
&+\int f_1B_n\psi-\int f_1n\RRm.
\end{aligned}
\]
Put $I(t)=\int f_1n\psi$. By \eqref{Hx},
\[
 \begin{aligned}
 (d_X)_x&=-Rv_x/(v^2H)-RH_x/(vH^2),\\
 (a_X)_x&=p_x/v-pv_x/v^2+(d_X)_xp+d_Xp_x,\\
 |(a_X)_x|+|(d_X)_x|&\le C(K+|z_x|+\varepsilon|r_x|).
 \end{aligned}
\]
Indeed, by \eqref{Hx}, $q_x=r_x+\bar q_x$ and $\theta_x=\zeta_x+\Theta_x$,
\[
 |H_x|\le C\tau_1\big[\varepsilon(|r_x|+K)+\varepsilon^2(|\zeta_x|+K)\big].
\]
Here we retain $r_x$ to use its space-time $L^2$ bound. By \eqref{f1} and the interpolation inequality $\|\psi\|_4^2\le C\|\psi\|_2^{3/2}\|\psi_x\|_2^{1/2}$,
\begin{align*}
 |I(T)|+|I(0)|+\iint|(f_1)_tn\psi|&\le CE(1+\int_0^T s^{-3/2}\,dt)\le CE,\\
 \iint|f_1|K\psi^2&\le C\delta G,\\
 \iint|f_1|(|z_x|+|r_x|)\psi^2
 &\le CE^{3/4}\int_0^T s^{-1/2}d_1^{3/2}\,dt\\
 &\le CD+CE^3\int_0^T s^{-2}\,dt\le C(D+E).
\end{align*}
In the last estimate we used $E\le1$ and
\[
 E^{3/4}s^{-1/2}d_1^{3/2}
 \le \tfrac34d_1^2+\tfrac14 E^3 s^{-2}.
\]
In particular this estimate does not require a time-uniform bound for $\|r_x\|_\infty$.
Integration by parts in the flux and stress terms gives
\begin{align*}
 -\int f_1d_X\psi {r}_x+\int f_1n{w}_x
 ={}&\int\omega^2(d_X\psi {r}-n{w})\\
 &+\int f_1(d_X\psi_x {r}-n_x {w})+\int f_1(d_X)_x\psi {r} .
\end{align*}
For any $\beta_p>0$, \eqref{f1} and Young's inequality give
\begin{align*}
 \iint\omega^2|d_X\psi {r}-n{w}|&\le\beta_p G_p+C_{\beta_p} D,\\
 \iint|f_1|(|\psi_x {r}|+|n_x{w}|)&\le C(D+\Kcal),\\
 \iint|f_1||(d_X)_x\psi {r}|&\le C\varepsilon D+C\iint({r}^2+f_1^2K^2\psi^2)\le C(D+\delta^2G),\\
 \iint|f_1q\psi{\zeta}_x|&\le C\varepsilon\iint|{r}{\zeta}_x|+C\iint({\zeta}_x^2+f_1^2K^2\psi^2)
 \le C(D+\delta^2G).
\end{align*}
More explicitly, the nonprofile contribution from $(d_X)_x$ satisfies
\[
 \iint |f_1|(|z_x|+\varepsilon|r_x|)|\psi r|
 \le C\|\psi\|_{L^\infty((0,T)\times\R)}
 \left(\iint(|z_x|^2+\varepsilon^2r_x^2)\right)^{1/2}Y^{1/2}\le C\varepsilon D.
\]
For the remaining terms we use \eqref{f1} and take the parameter in \eqref{pair} equal to $1$.
\begin{align*}
\iint |f_1|Km|\psi|&\le C\delta G,\\
\iint |f_1|K|y||\psi|&\le C(D+\delta^2G),\\
\iint |f_1||y|^2|\psi|&\le C\varepsilon D,\\
\iint |f_1||\Lcal|(|\psi|+|n|)&\le C(D+E^{1/3}R_{4/3}).
\end{align*}
Taking $c_p=\min\{1,a_0\}/2$, it follows that
\[
 c_pG_p\le I(T)-I(0)+\beta_p G_p+C_{\beta_p}(E+D+\Kcal+N(E)+\delta G).
\]
Choosing $\beta_p=c_p/2$, we obtain
\begin{equation}\label{Gp}
 G_p\le C(E+D+\Kcal+N(E))+C\delta G.
\end{equation}
\end{proof}
\begin{lemma}[Gaussian estimate]\label{heatlem}
Under \eqref{bootstrap}, with $\delta$ sufficiently small,
\begin{equation}\label{heat}
G\le C_G(E+D+N(E)).
\end{equation}
Here $C_G$ is independent of the Young parameter $\eta$ in the energy estimates.
\end{lemma}
\begin{proof}

Fix $\beta_h=1/(32\alpha)$ and $\beta_p=c_p/2$ in Lemmas~\ref{entropyestimate} and \ref{acousticestimate}, respectively. Both choices depend only on the fixed weight and the admissible neighborhood of $X_*$.

Put $d_p=\ln(p/P)$. Since $h=C_v\ln k+R\ln l$ and $d_p=\ln k-\ln l$, we obtain
\[
\begin{aligned}
\ln l&=(h-C_vd_p)/(C_v+R),\\
\ln k&=(h+Rd_p)/(C_v+R).
\end{aligned}
\]
By the mean value theorem,
\[
\begin{aligned}
|d_p|&\le C|n|,\\
|\phi|+|{\zeta}| &\le C(|\ln l|+|\ln k|)\le C(|h|+|n|).
\end{aligned}
\]
Multiplying the squared inequality by $\omega^2$ and integrating gives $G\le C(G_h+G_p)$. Combining \eqref{Gh}, \eqref{Gp} and \eqref{budget} yields
\[G\le C(G_h+G_p)\le C(E+D+N(E))+C(\delta+\delta^2)G.\]
Taking $\delta$ sufficiently small gives \eqref{heat}.
\end{proof}

\subsection{Differentiated equations and commutators}
For $j=1,2$ let $f_j=\partial_x^jf$ for $f=\phi,\psi,\zeta,r,w$. We use $\partial_x^j F_i$ for derivatives of the sources. From \eqref{scalar},
\begin{equation}\label{deriv}
 \begin{cases}
 \phi_{j,t}-\psi_{j,x}=0,\\
 \psi_{j,t}-a\phi_{j,x}+b\zeta_{j,x}-w_{j,x}=\mathcal R_2^j,\\
 H\zeta_{j,t}-c_q\zeta_{j,x}+p\psi_{j,x}+r_{j,x}=\mathcal R_3^j,\\
 \tau_1r_{j,t}+vr_j+\kappa\zeta_{j,x}=\mathcal R_4^j,\\
 \tau_2w_{j,t}+vw_j-\mu\psi_{j,x}=\mathcal R_5^j.
 \end{cases}
\end{equation}
\begin{lemma}\label{commlem}
For $0\le j\le2$, with $\mathcal R_i^0=F_i$,
\begin{equation}\label{comm}
 \sum_{i=2}^5\|\mathcal R_i^j\|_2\le C\varepsilon\,d_1+Cb_1 .
\end{equation}
\end{lemma}
\begin{proof}
The first derivatives give
\begin{align*}
 \mathcal R_2^1&=(F_2)_x+a_x\phi_x-b_x\zeta_x,\\
 \mathcal R_3^1&=(F_3)_x-H_x\zeta_t+(c_q)_x\zeta_x-p_x\psi_x,\\
 \mathcal R_4^1&=(F_4)_x-v_xr,\\
 \mathcal R_5^1&=(F_5)_x-v_xw .
\end{align*}
For the second derivatives we have
\begin{align*}
 \mathcal R_2^2&=(F_2)_{xx}+2a_x\phi_{xx}+a_{xx}\phi_x-2b_x\zeta_{xx}-b_{xx}\zeta_x,\\
 \mathcal R_3^2&=(F_3)_{xx}-2H_x\zeta_{xt}-H_{xx}\zeta_t\\
 &\quad+2(c_q)_x\zeta_{xx}+(c_q)_{xx}\zeta_x-2p_x\psi_{xx}-p_{xx}\psi_x,\\
 \mathcal R_4^2&=(F_4)_{xx}-2v_xr_x-v_{xx}r,\\
 \mathcal R_5^2&=(F_5)_{xx}-2v_xw_x-v_{xx}w .
\end{align*}
We have already estimated $\partial_x^j F_i$ in Lemma~\ref{sourcelem}. For $A=a,b,p,v$ and $f=\phi_x,\psi_x,\zeta_x,r,w$, \eqref{chain} gives
\begin{align*}
 \|A_xf\|_2+\|A_xf_x\|_2&\le C\varepsilon\,d_1,\\
 \|A_{xx}f\|_2&\le C(\|K\|_\infty+\|z_x\|_\infty^2)\|f\|_2
   +C\|z_{xx}\|_2\|f\|_\infty\le C\varepsilon\,d_1 .
\end{align*}
In particular, the two relaxation equations involve the
commutators $[\partial_x^j,v]f$, $f=r,w$, $j=1,2$. Explicitly,
\begin{align*}
 \|v_x f\|_2+2\|v_x f_x\|_2+\|v_{xx}f\|_2
 &\le C\|v_x\|_\infty\|f\|_{H^1}
 +C(\|\phi_{xx}\|_2\|f\|_\infty
        +\|V_{xx}\|_\infty\|f\|_2)\\
 &\le C\varepsilon d_1.
\end{align*}
This uses only the macroscopic $H^2$ and the relaxing $H^1$
smallness. There is no division by either $\tau_1$ or $\tau_2$.
The time derivative commutator is estimated using \eqref{Hbounds} and \eqref{time}, giving
\[
 \|H_x\zeta_t\|_2+\|2H_x\zeta_{xt}\|_2+\|H_{xx}\zeta_t\|_2
 \le C\varepsilon^2\|\zeta_t\|_{H^1}\le C\varepsilon^2(d_1+b_1).
\]
It remains to consider the transport coefficient. We have
\[
 \begin{aligned}
 (c_q)_x&=q_x/\theta-q\theta_x/\theta^2,\\
 (c_q)_{xx}&=q_{xx}/\theta-2q_x\theta_x/\theta^2
                  -q\theta_{xx}/\theta^2+2q\theta_x^2/\theta^3.
 \end{aligned}
\]
In this case there is no factor $\tau_1$. For the first derivative use the estimate in Lemma~\ref{timelem}. At order two we use $\|\zeta_{xx}\|_2\le C\varepsilon$ and $\|r_x\|_\infty\le C d_1(t)$, rather than any unweighted pointwise smallness of $r_x$. Hence
\begin{align*}
 \|(c_q)_x\zeta_{xx}\|_2
 &\le C\|r_x\|_\infty\|\zeta_{xx}\|_2
   +C(\|\bar q_x\|_\infty+\|q\theta_x\|_\infty)\|\zeta_{xx}\|_2\le C\varepsilon\,d_1,\\
 \|q_{xx}\zeta_x\|_2&\le\|r_{xx}\|_2\|\zeta_x\|_\infty
                      +\|\bar q_{xx}\|_\infty\|\zeta_x\|_2\le C\varepsilon\,d_1,\\
 \|q_x\theta_x\zeta_x\|_2&\le \|\theta_x\|_\infty
  (\|r_x\|_2\|\zeta_x\|_\infty+\|\bar q_x\|_\infty\|\zeta_x\|_2)\le C\varepsilon^2d_1,\\
 \|q\theta_{xx}\zeta_x\|_2&\le C\varepsilon(\|\zeta_{xx}\|_2\|\zeta_x\|_\infty+
                     \|\Theta_{xx}\|_\infty\|\zeta_x\|_2)\le C\varepsilon^2d_1,\\
 \|q\theta_x^2\zeta_x\|_2&\le C\varepsilon^3d_1 .
\end{align*}
In particular, pairing the two transport terms with $\zeta_{xx}/\theta$ costs at most
\[
 C\int_0^T
 \big(2\|(c_q)_x\zeta_{xx}\|_2+\|(c_q)_{xx}\zeta_x\|_2\big)
 \|\zeta_{xx}\|_2\,dt
 \le C\varepsilon\int_0^T d_1^2\,dt\le C\varepsilon D.
\]
By \eqref{Hbounds}, the two terms in $[\partial_x^2,H]\zeta_t$ satisfy
\begin{align*}
 \iint 2|H_x\zeta_{xt}\zeta_{xx}|
 &\le C\varepsilon^2\int_0^T\|\zeta_{xt}\|_2\|\zeta_{xx}\|_2\,dt,\\
 \iint |H_{xx}\zeta_t\zeta_{xx}|
 &\le C\varepsilon^2\int_0^T\|\zeta_t\|_\infty\|\zeta_{xx}\|_2\,dt .
\end{align*}
By \eqref{time} and the Sobolev inequality, their sum is bounded by $C\varepsilon^2(D+\Kcal+R_2)$.
This accounts for every term in \eqref{deriv}.
\end{proof}

\subsection{Higher order energy estimates}
For $j=1,2$ define
\begin{align*}
 \mathcal E_j&=\frac12\int\left(a\phi_j^2+\psi_j^2+
  \frac H\theta\zeta_j^2+\frac{\tau_1}{\kappa\theta}r_j^2
                        +\frac{\tau_2}{\mu}w_j^2\right),\\
 \mathcal D_j&=\int\left(\frac{v}{\kappa\theta}r_j^2+\frac v\mu w_j^2\right).
\end{align*}
\begin{lemma}\label{highlem}
For $0<\eta\le1$,
\begin{equation}\label{high}
 \sum_{j=1}^2\left(\sup_{t\le T}\mathcal E_j(t)+\int_0^T\mathcal D_j\,dt\right)
 \le C_\eta(N(E)+\Kcal)+C(\varepsilon+\eta)D.
\end{equation}
The last constant is independent of $\eta$.
\end{lemma}
\begin{proof}
Multiply the equations in \eqref{deriv} successively by
\[
 a\phi_j,\qquad \psi_j,\qquad \zeta_j/\theta,\qquad r_j/(\kappa\theta),\qquad w_j/\mu .
\]
Using $b=p/\theta$, the highest spatial derivatives combine into
\[
 \int\left[a(\phi_j\psi_j)_x-b(\psi_j\zeta_j)_x
   -\theta^{-1}(\zeta_jr_j)_x+(\psi_j w_j)_x
   +\frac q{2\theta^2}(\zeta_j^2)_x\right].
\]
Integration by parts gives
\begin{equation}\label{highid}
\begin{aligned}
 \frac d{dt}\mathcal E_j+\mathcal D_j
 &=\frac12\int\left[a_t\phi_j^2+(H/\theta)_t\zeta_j^2
                 -\frac{\tau_1\theta_t}{\kappa\theta^2}r_j^2\right]\\
 &\quad+\int\left[-a_x\phi_j\psi_j+b_x\psi_j\zeta_j+
           (\theta^{-1})_x r_j\zeta_j
                 -\frac12(q/\theta^2)_x\zeta_j^2\right]\\
 &\quad+\int\left[\mathcal R_2^j\psi_j+\mathcal R_3^j\frac{\zeta_j}{\theta}
      +\mathcal R_4^j\frac{r_j}{\kappa\theta}+\mathcal R_5^j\frac{w_j}{\mu}\right].
\end{aligned}
\end{equation}
By $\tau_1q_t=-vq-\kappa\theta_x$ and $v_t=u_x$,
\begin{align*}
 a_t&=R\theta_t/v^2-2R\theta u_x/v^3,\\
 (H/\theta)_t&=-\frac{C_v\theta_t}{\theta^2}+
 \frac{vq^2}{\kappa\theta^3}+\frac{q\theta_x}{\theta^3}
 +\frac{3\tau_1q^2\theta_t}{2\kappa\theta^4}.
\end{align*}
The absolute values of these coefficients and of $\theta_t/\theta^2$ are bounded by $C(\varepsilon+d_1+b_1)$ by \eqref{thetatinf}. Applying \eqref{weightedtime} to $\phi_j,\zeta_j,\sqrt{\tau_1}r_j$ bounds the first line of \eqref{highid} in $L^1(0,T)$ by $C\varepsilon(D+\Kcal+R_2)$. No derivative of the coefficient of $w_j^2$ occurs.

For the second line the first three products contribute at most $C\varepsilon D$. The last one satisfies
\[
 \iint |(q/\theta^2)_x|\zeta_j^2
 \le C\varepsilon D+C\int_0^T\|r_x\|_\infty\|\zeta_j\|_2^2dt
 \le C\varepsilon D+C\varepsilon\int_0^T d_1\|\zeta_j\|_2dt\le C\varepsilon D .
\]
By \eqref{comm}, the last line contributes at most
\[
 C\int_0^T(\varepsilon d_1+b_1)d_1\,dt\le C(\varepsilon+\eta)D+C_\eta(\Kcal+R_2).
\]
At the initial time the uniform coefficient bounds give
\[
 \sum_{j=1}^2\mathcal E_j(0)
 \le C\big(\|z_0\|_{H^2}^2+\tau_1\|r_0\|_{H^2}^2
                       +\tau_2\|w_0\|_{H^2}^2\big)
 \le CE_0\le C(I_0^2+\delta^2).
\]
Integrating and taking the energy supremum and the terminal
dissipation separately gives \eqref{high}. In particular, the
initial second derivatives of $r$ and $w$ enter only with their
respective relaxation weights.
\end{proof}

\subsection{Dissipation of the macroscopic gradients}
Put
\[
 D_\theta=\int_0^T\|\zeta_x\|_{H^1}^2dt,\quad
 D_u=\int_0^T\|\psi_x\|_{H^1}^2dt,\quad
 D_v=\int_0^T\|\phi_x\|_{H^1}^2dt.
\]
\begin{lemma}\label{macrolem}
For $\varepsilon$ sufficiently small,
\begin{equation}\label{macro}
 D\le C_D(E+Y+\Kcal+R_2).
\end{equation}
Here $C_D$ is independent of the parameter $\eta$ in \eqref{low} and \eqref{high}.
\end{lemma}
\begin{proof}
We use \eqref{scalar} for $j=0$ and \eqref{deriv} for $j=1$, with $f_0=f$ in derivative subscripts in this proof. For either $(f,\tau,g)=(r,\tau_1,\zeta)$ or $(w,\tau_2,\psi)$, at both endpoints we have
\[
 \tau|\ip{f_j}{g_{j,x}}|
 \le \frac{\sqrt{\tau}}2
 \big(\tau\|f_j\|_2^2+\|g_{j,x}\|_2^2\big)\le E .
\] In particular
\begin{equation}\label{srcintegral}
 \sum_{j=0}^1\sum_{i=2}^5\int_0^T\|\mathcal R_i^j\|_2^2\,dt
 \le C\varepsilon^2D+C(\Kcal+R_2).
\end{equation}
All the cross terms below satisfy the integration formula
\[
 [\ip{f}{g_x}]_0^t=\int_0^t(\ip{f_t}{g_x}-\ip{f_x}{g_t})\,d\sigma
\]
for $f,g\in C_tH^1_x\cap C^1_tL^2_x$, by convolution in space.

\noindent\textit{Step 1. The temperature.}
Multiply the heat flux equation by $\zeta_{j,x}$. We get
\begin{equation}\label{cross1}
\begin{aligned}
 \tau_1\frac d{dt}\ip{r_j}{\zeta_{j,x}}+\kappa\|\zeta_{j,x}\|_2^2
 &=-\ip{vr_j}{\zeta_{j,x}}-\tau_1\ip{r_{j,x}}{\zeta_{j,t}}\\
 &\quad+\ip{\mathcal R_4^j}{\zeta_{j,x}} .
\end{aligned}
\end{equation}
For $0<\rho\le1$ the three terms satisfy
\begin{align*}
 |\ip{vr_j}{\zeta_{j,x}}|&\le (\kappa/4)\|\zeta_{j,x}\|_2^2+C\|r_j\|_2^2,\\
 \tau_1|\ip{r_{j,x}}{\zeta_{j,t}}|&\le\rho\|\zeta_{j,t}\|_2^2+C_\rho\|r_{j,x}\|_2^2,\\
 |\ip{\mathcal R_4^j}{\zeta_{j,x}}|&\le(\kappa/4)\|\zeta_{j,x}\|_2^2+C\|\mathcal R_4^j\|_2^2 .
\end{align*}
Since $\tau_1|\ip{r_j}{\zeta_{j,x}}|\le CE$, integration, summation and \eqref{time}, \eqref{srcintegral} yield
\begin{equation}\label{tempD}
 D_\theta\le CE+C_\rho Y+C(\rho+\varepsilon^2)D+C(\Kcal+R_2).
\end{equation}

\noindent\textit{Step 2. The velocity.}
Testing the stress equation against $-\psi_{j,x}$ yields
\begin{equation}\label{cross2}
\begin{aligned}
 -\tau_2\frac d{dt}\ip{w_j}{\psi_{j,x}}+\mu\|\psi_{j,x}\|_2^2
 &=\ip{vw_j}{\psi_{j,x}}+\tau_2\ip{w_{j,x}}{\psi_{j,t}}\\
 &\quad-\ip{\mathcal R_5^j}{\psi_{j,x}} .
\end{aligned}
\end{equation}
The sum of the absolute values on the right is bounded by
\[
 (\mu/2)\|\psi_{j,x}\|_2^2+\rho\|\psi_{j,t}\|_2^2
 +C_\rho\|w_j\|_{H^1}^2+C\|\mathcal R_5^j\|_2^2.
\]
Using $\tau_2|\ip{w_j}{\psi_{j,x}}|\le CE$ and \eqref{time}, we get
\begin{equation}\label{velD}
 D_u\le CE+C_\rho Y+C(\rho+\varepsilon^2)D+C(\Kcal+R_2).
\end{equation}

\noindent\textit{Step 3. The specific volume.}
Multiply the momentum equation by $-\phi_{j,x}$. Since $\phi_{j,t}=\psi_{j,x}$, it follows that
\begin{equation}\label{cross3}
\begin{aligned}
 -\frac d{dt}\ip{\psi_j}{\phi_{j,x}}+\int a\phi_{j,x}^2
 &=\|\psi_{j,x}\|_2^2+\ip{b\zeta_{j,x}}{\phi_{j,x}}\\
 &\quad-\ip{w_{j,x}}{\phi_{j,x}}-\ip{\mathcal R_2^j}{\phi_{j,x}} .
\end{aligned}
\end{equation}
For a fixed lower bound $a\ge a_1>0$, each of the last three products is at most $(a_1/6)\|\phi_{j,x}\|_2^2$ plus a constant times the squared norm of its first factor. The endpoint terms are bounded by $CE$. Hence
\[
 D_v\le C(E+D_u+D_\theta+Y+\Kcal+R_2)+C\varepsilon^2D .
\]
Substituting \eqref{tempD} and \eqref{velD} in $D=D_v+D_\theta+D_u+Y$ gives
\[
 D\le C_\rho(E+Y+\Kcal+R_2)+C_0(\rho+\varepsilon^2)D .
\]
First fix $\rho$ with $C_0\rho\le1/4$ and then restrict $\varepsilon$ by $C_0\varepsilon^2\le1/4$. This proves \eqref{macro}.
\end{proof}

\subsection{Closing the energy estimates}
\begin{proof}[Proof of Proposition~\ref{priorprop}]
Put $B_1=E+Y$. The unweighted bound on $M$ is kept separate. Adding \eqref{low} and \eqref{high}, and using \eqref{heat}, \eqref{macro} and \eqref{budget}, we have, after enlarging fixed constants,
\begin{equation}\label{three}
 \begin{aligned}
 B_1&\le C_\eta N(E)+C_L(\varepsilon+\eta)D+(C\delta+C_\eta\delta^2)G,\\
 G&\le C_G(B_1+D+N(E)),\\
 D&\le C_D(B_1+N(E)+\delta^2G).
 \end{aligned}
\end{equation}
To see that the passage to $B_1$ is uniform, set
\[
 \mathscr A(t)=\int\mathcal H_0(t,x)\,dx+\mathcal E_1(t)+\mathcal E_2(t).
\]
By \eqref{smallbounds} and Taylor's formula,
\begin{align*}
 \mathscr A(t)&\asymp\|z(t)\|_{H^2}^2+\tau_1\|r(t)\|_{H^2}^2+\tau_2\|w(t)\|_{H^2}^2,\\
 \iint |y|^2+\sum_{j=1}^2\int_0^T\mathcal D_j\,dt&\asymp Y .
\end{align*}
Only the first comparison uses relaxation weights. In passing from the separate estimates to the sum, we use the supremum of each energy and the dissipation at $T$. Any fixed number of terms of size $\eta D$ is included in $C_L\eta D$. The constants $C_L,C_G,C_D$ are independent of $\eta$. The last two inequalities yield
\[
 (1-C_DC_G\delta^2)D\le C_D(1+C_G\delta^2)(B_1+N(E)).
\]
Restrict $\delta_0$ so that $C_DC_G\delta_0^2\le1/2$ and $C_G\delta_0^2\le1$. Then
\[
 \begin{aligned}
 D&\le C_D'(B_1+N(E)),\\
 G&\le C_G'(B_1+N(E)),
 \end{aligned}
\]
where $C_D'=4C_D$ and $C_G'=C_G(1+C_D')$. Fix $\eta$, decrease $\varepsilon$ and finally decrease $\delta_0$ so that, in this order,
\[
 \begin{aligned}
 C_LC_D'\eta&\le1/8,\\
 C_LC_D'\varepsilon&\le1/8,\\
 C_G'(C\delta_0+C_\eta\delta_0^2)&\le1/4 .
 \end{aligned}
\]
Indeed, the coefficient of $B_1+N(E)$ arising from the two feedback terms is
\[
 \Lambda=C_L C_D'(\varepsilon+\eta)+C_G'(C\delta+C_\eta\delta^2)
 \le\tfrac18+\tfrac18+\tfrac14=\tfrac12 .
\]
The first inequality in \eqref{three} gives $B_1\le C_\eta' N(E)+B_1/2$. Substituting back, we find
\[
 E+D+G\le C_*\big(I_0^2+\delta^2+R_2+E^{1/3}R_{4/3}\big).
\]
By Young's inequality,
\[
 C_*E^{1/3}R_{4/3}\le E/2+C R_{4/3}^{3/2}.
\]
Since $R_2+R_{4/3}^{3/2}\le C\delta^2$ by \eqref{R2} and \eqref{R43}, we obtain
\[
 E+D+G\le C(I_0^2+\delta^2).
\]
Now \eqref{Mbound} and \eqref{small} give the same bound on $M$.
All initial terms in this argument are bounded by the weighted
energy $E_0$; the nonlinear estimates use
\eqref{weightedsmallness} and \eqref{budget}. None of these choices
uses smallness of the unweighted $H^2$ norms of the initial relaxing
variables, a lower bound on either relaxation time, or a bound on
their ratio.
\end{proof}

\section{Proof of the main theorem}\label{finish}
\begin{proof}[Proof of Theorem~\ref{thm}]
\textit{Global existence.} By $E(0)+M(0)=E_0$ and \eqref{small},
$\delta+\sqrt{E(0)}+\sqrt{M(0)}\le C(I_0+\delta)$.
The initial state therefore belongs to a fixed compact subset of the
admissible region when $I_0+\delta$ is small, by the embeddings
$H^1(\R)\hookrightarrow L^\infty(\R)$ for $y_0$ and
$H^2(\R)\hookrightarrow W^{1,\infty}(\R)$ for $z_0$.
This assertion is independent of the unweighted $H^2$ size of $y_0$. Let $C_*$ be the constant in \eqref{aprioribound}. Choose $\varepsilon_0\le\delta_0$ so small that the initial bound is less than $\varepsilon/2$ and
\[
 (1+\sqrt{2C_*})\varepsilon_0<\varepsilon/2 .
\]
At a first time of equality in \eqref{bootstrap}, Proposition~\ref{priorprop} would give $\delta+\sqrt E+\sqrt M<\varepsilon/2$. Thus \eqref{smallbounds} holds throughout the lifespan. For each fixed positive pair the unweighted $H^2$ norm is finite since
\[
 \|r\|_{H^2}^2\le E/\tau_1,\qquad
 \|w\|_{H^2}^2\le E/\tau_2 .
\]
These two bounds are used only for continuation at fixed positive relaxation times. In particular, neither is substituted into the estimates of Section~\ref{apriori}. The local existence result in Section~\ref{local} gives the continuation criterion. Taking $T\to\infty$ in \eqref{aprioribound} gives \eqref{uniform}.

\noindent\textit{Large-time behavior.}
By \eqref{time}, $z_x$ and $z_{xt}$ belong to $L^2(0,\infty;L^2)$. Thus $\Psi(t)=\|z_x(t)\|_2^2$ is integrable and
\[
 \int_0^\infty|\Psi'(t)|\,dt\le
 \int_0^\infty(\|z_x\|_2^2+\|z_{xt}\|_2^2)\,dt<\infty .
\]
Hence $\Psi(t)\to0$. By interpolation,
\[
 \|z\|_\infty^2+\|z_x\|_\infty^2
 \le C(\|z\|_2+\|z_{xx}\|_2)\|z_x\|_2\longrightarrow0.
\]
For the two relaxing variables we retain the time weights. By \eqref{scalar}, \eqref{src} and $\|v_x\|_\infty\le C\varepsilon$,
\[
 \tau_1\|r_t\|_{H^1}+\tau_2\|w_t\|_{H^1}\le C(d_1+b_1).
\]
Consequently, for $(f,\tau)=(r,\tau_1)$ or $(w,\tau_2)$,
\[
 \int_0^\infty\left|\frac{d}{dt}\big(\tau\|f\|_{H^1}^2\big)\right|\,dt
 \le 2\left(\int_0^\infty\|f\|_{H^1}^2dt\right)^{1/2}
 \left(\int_0^\infty\tau^2\|f_t\|_{H^1}^2dt\right)^{1/2}
 \le C(I_0^2+\delta^2) .
\]
Since $\tau\|f\|_{H^1}^2$ is also integrable, it tends to zero. For each fixed $\tau>0$, this implies $\|f\|_{H^1}\to0$. By \eqref{uniform} and one-dimensional interpolation,
\[
 \|f\|_{W^{1,\infty}}^2\le C\|f\|_{H^1}\|f\|_{H^2}
 \le C((I_0^2+\delta^2)/\tau)^{1/2}\|f\|_{H^1}\longrightarrow0.
\]
This last implication is for fixed parameters and gives no uniform rate of convergence.

\noindent\textit{Convergence to the wave.} The unique solution of \eqref{model}--\eqref{initial} is $X=\B+Z$. On each finite time interval $\B_x,\B_t\in C([0,T];H^1)$ and $(\bar q,\bar S)\in C([0,T];H^2)$ by the profile formulas. Since
\[
 W_B(t)-W_0^r=W_B(0)-W_0^r+\int_0^t\partial_\sigma W_B(\sigma)\,d\sigma,
\]
we have \eqref{physical}. Finally,
\[
 \|(W-W^a,q,S)\|_{W^{1,\infty}}
 \le \|Z\|_{W^{1,\infty}}+
 \|(W_B-W^a,\bar q,\bar S)\|_{W^{1,\infty}}\longrightarrow0
\]
by \eqref{matchinf} and the decay just proved.
\end{proof}

\section{Global relaxation limit}\label{relaxation}
\begin{proof}[Proof of Theorem~\ref{thm:relaxation}]
Put $A_0=\mathcal I_0^2+\delta^2$ and $W_B=(V,U,\Theta)$.
The profile \eqref{profile} is independent of
$\boldsymbol{\tau}=(\tau_1,\tau_2)$. By \eqref{uniform},
\eqref{time}, \eqref{budget} and \eqref{R2},
\begin{equation}\label{relaxprior}
\begin{aligned}
 &\|z^{\boldsymbol{\tau}}\|_{L^\infty H^2}^2+
 \|y^{\boldsymbol{\tau}}\|_{L^\infty H^1}^2+
 \|z^{\boldsymbol{\tau}}_x\|_{L^2 H^1}^2+
 \|z^{\boldsymbol{\tau}}_t\|_{L^2 H^1}^2\\
 &\qquad+\|y^{\boldsymbol{\tau}}\|_{L^2 H^2}^2+
 \|\omega z^{\boldsymbol{\tau}}\|_{L^2 L^2}^2
 \le CA_0 ,
\end{aligned}
\end{equation}
where all time norms in this display are over $(0,\infty)$.
Moreover $0<c\le v^{\boldsymbol{\tau}},\theta^{\boldsymbol{\tau}}\le C$.
We suppress superscripts when no confusion arises.

\smallskip
\noindent\textit{Step 1. The constitutive defects.}
Define
\[
 F_q=-\kappa\theta_x/v,\qquad F_S=\mu u_x/v,
 \qquad e_q=q-F_q,\qquad e_S=S-F_S .
\]
The bounds in \eqref{gauss} and \eqref{qSdecay} imply
\[
 \|(W_B)_t\|_{L^2(0,\infty;H^1)}\le C\delta,
 \qquad \sup_{t\ge0}\|(W_B)_x(t)\|_{H^1}\le C\delta .
\]
Hence \eqref{relaxprior} gives
\[
 \|W_t\|_{L^2(0,\infty;H^1)}^2\le CA_0,
 \qquad \sup_{t\ge0}\|W_x(t)\|_{H^1}^2\le CA_0 .
\]
Since $1/v$ is bounded and $u_x,\theta_x$ are uniformly bounded,
the identities
\[
 (F_q)_t=-\kappa\theta_{xt}/v+\kappa\theta_x v_t/v^2,
 \qquad
 (F_S)_t=\mu u_{xt}/v-\mu u_xv_t/v^2
\]
give
\begin{equation}\label{equiltime}
 \|(F_q)_t\|_{L^2(0,\infty;L^2)}^2+
 \|(F_S)_t\|_{L^2(0,\infty;L^2)}^2\le CA_0.
\end{equation}
For either $(e,F,\tau)=(e_q,F_q,\tau_1)$ or
$(e_S,F_S,\tau_2)$, the corresponding relaxation equation is
\[
 \tau e_t+ve=-\tau F_t .
\]
Testing by $e$ and using the positive lower bound for $v$ gives
\begin{equation}\label{defectenergy}
 \tau\frac{d}{dt}\|e\|_2^2+c\|e\|_2^2
 \le C\tau^2\|F_t\|_2^2 .
\end{equation}
By the weighted initial assumptions, in particular the unweighted
$H^1$ bound for the initial heat flux and stress and the $H^1$ bound
for $\partial_xW_0$, we have $\|e(0)\|_2^2\le CA_0$.
No unweighted initial $H^2$ bound or initial compatibility condition
is used here. Integrating \eqref{defectenergy}
over $(0,T)$ and letting $T\to\infty$ yields
\[
 \int_0^\infty\|e\|_2^2\,dt
 \le C\tau\|e(0)\|_2^2+C\tau^2\int_0^\infty\|F_t\|_2^2\,dt
 \le C\tau A_0 .
\]
This proves \eqref{defectbound}. Solving the scalar differential
inequality \eqref{defectenergy} also gives
\begin{equation}\label{defectpointwise}
\begin{aligned}
 \|e(t)\|_2^2
 &\le e^{-ct/\tau}\|e(0)\|_2^2+
        C\tau\int_0^t e^{-c(t-\sigma)/\tau}\|F_t(\sigma)\|_2^2d\sigma\\
 &\le C A_0(e^{-ct/\tau}+\tau).
\end{aligned}
\end{equation}
Thus the initial constitutive mismatch does not obstruct
strong convergence away from the initial time.

\smallskip
\noindent\textit{Step 2. Compactness on finite time intervals.}
Let $\boldsymbol{\tau}_n\to(0,0)$ be an arbitrary sequence.
By weak and weak-star compactness, \eqref{relaxprior} yields,
after extraction, global weak limits of
$z^{\boldsymbol{\tau}_n}$, $z_x^{\boldsymbol{\tau}_n}$,
$z_t^{\boldsymbol{\tau}_n}$, $y^{\boldsymbol{\tau}_n}$ and
$\omega z^{\boldsymbol{\tau}_n}$ in their respective spaces
(the $L^\infty$ bounds are understood in the weak-star sense).
To identify the limits, let $T>0$ and $J\subset\R$ be a bounded
interval. The restrictions of $z^{\boldsymbol{\tau}_n}$ to $J$
are bounded in $L^\infty(0,T;H^2(J))$ and satisfy
\[
 \|z^{\boldsymbol{\tau}_n}(t)-z^{\boldsymbol{\tau}_n}(s)\|_{H^1(J)}
 \le |t-s|^{1/2}\|z^{\boldsymbol{\tau}_n}_t\|_{L^2(0,T;H^1(J))}
 \le C A_0^{1/2}|t-s|^{1/2}.
\]
The compact embedding $H^2(J)\hookrightarrow H^1(J)$ and the
Arzela--Ascoli theorem therefore give compactness in
$C([0,T];H^1(J))$. Interpolation with the uniform $H^2(J)$ bound
gives compactness in $C([0,T];H^s(J))$ for every $0\le s<2$.
Diagonal extraction over increasing time intervals and bounded
spatial intervals gives a single limit $z^0$ on
$[0,\infty)\times\R$. Thus
$W^{\boldsymbol{\tau}_n}=W_B+z^{\boldsymbol{\tau}_n}$ converges
strongly to $W^0=W_B+z^0$ in these local spaces. In particular
$W^0(0)=W_0$ and both $v^0$ and $\theta^0$ have the same
positive lower bounds as the approximating solutions.

By the strong convergence in $C([0,T];H^1(J))$ and the continuous
embedding $H^1(J)\hookrightarrow L^\infty(J)$,
\[
 (F_q^{\boldsymbol{\tau}_n},F_S^{\boldsymbol{\tau}_n})
 \longrightarrow (-\kappa\theta^0_x/v^0,\mu u^0_x/v^0)
       =(q^0,S^0)\quad\text{in }C([0,T];L^2(J)).
\]
Together with \eqref{defectbound} this yields strong convergence
of $(q^{\boldsymbol{\tau}_n},S^{\boldsymbol{\tau}_n})$ in
$L^2(0,T;L^2(J))$, and \eqref{defectpointwise} yields convergence
in $C([t_0,T];L^2(J))$ for every $t_0>0$.
The uniform $L^2(0,T;H^2(J))$ bound, following from
\eqref{relaxprior} and the smoothness of the fixed profile, then gives
the asserted strong $L^2(0,T;H^s(J))$ convergence for $0\le s<2$
by interpolation. In particular, the global weak limit of
$y^{\boldsymbol{\tau}_n}$ is
$y^0=(q^0-\bar q,S^0-\bar S)$.

\smallskip
\noindent\textit{Step 3. Passage to the limiting equations.}
We pass to the limit in the conservative equations
\eqref{conservation}. Since $W^{\boldsymbol{\tau}_n}$ converges
strongly locally and $v^{\boldsymbol{\tau}_n}$ is bounded away
from zero, the pressure and the convective terms converge strongly
on compact space-time sets. By \eqref{relaxprior} and the uniform
$H^1$ bounds of the profile fluxes,
\[
 \sup_{t\ge0}\big(\|q^{\boldsymbol{\tau}_n}(t)\|_{H^1}^2+
                    \|S^{\boldsymbol{\tau}_n}(t)\|_{H^1}^2\big)
 \le CA_0 .
\]
The additional energy terms satisfy
\[
 \sup_{t\ge0}\left\|
 \frac{\tau_{1,n}(q^{\boldsymbol{\tau}_n})^2}{2\kappa\theta^{\boldsymbol{\tau}_n}}
 +\frac{\tau_{2,n}(S^{\boldsymbol{\tau}_n})^2}{2\mu}
 \right\|_1
 \le C(\tau_{1,n}+\tau_{2,n}) A_0\longrightarrow0 .
\]
Using the convergence of the flux and stress,
\eqref{conservation} passes to
\[
 \begin{cases}
 v^0_t-u^0_x=0,\\
 u^0_t+(p^0-S^0)_x=0,\\
 (C_v\theta^0+(u^0)^2/2)_t+
       (p^0u^0+q^0-u^0S^0)_x=0
 \end{cases}
\]
in distributions. The initial terms pass to the classical initial
energy and momentum by the same estimates and $W^0(0)=W_0$.
Substituting $q^0=-\kappa\theta^0_x/v^0$ and
$S^0=\mu u^0_x/v^0$, and subtracting the kinetic energy equation
from the total energy equation, we obtain \eqref{classicalNSF}.
These operations are justified by the local Sobolev regularity inherited
from \eqref{relaxprior}. In fact $z^0$ has the regularity in
\eqref{limitregularity}, and its time derivative in $L^2H^1$ gives
the continuous $H^1$ representative on each finite time interval.
The equations hold almost everywhere, and the limit retains the
prescribed far-field states since $z^0(t)\in H^1(\R)$.
By weak lower semicontinuity in \eqref{relaxprior},
the limit satisfies \eqref{limitbound} on $(0,\infty)$.
In particular no constant grows with the time interval in these
estimates. This gives a global strong solution in the stated class.

\smallskip
\noindent\textit{Step 4. Uniqueness and convergence of the full family.}
Let $(v_i,u_i,\theta_i)$, $i=1,2$,
be two solutions in \eqref{limitregularity} with the same initial
data and positive lower bounds. On a finite interval write
$(a,b,c)=(v_1-v_2,u_1-u_2,\theta_1-\theta_2)$ and $p_i=R\theta_i/v_i$.
Their differences satisfy
\[
\begin{aligned}
 a_t&=b_x,\\
 b_t+(p_1-p_2)_x&=\mu\big(b_x/v_1+u_{2x}(1/v_1-1/v_2)\big)_x,\\
 C_vc_t+p_1b_x+(p_1-p_2)u_{2x}
 &=\kappa\big(c_x/v_1+\theta_{2x}(1/v_1-1/v_2)\big)_x\\
 &\quad+\mu\big(u_{1x}^2/v_1-u_{2x}^2/v_2\big).
\end{aligned}
\]
The bounds on the states and their first spatial derivatives give
\[
 |p_1-p_2|+|1/v_1-1/v_2|\le C(|a|+|c|),
 \qquad
 |u_{1x}^2/v_1-u_{2x}^2/v_2|\le C(|b_x|+|a|).
\]
Testing by $a,b,c$, respectively, and integrating by parts,
Young's inequality absorbs the terms containing $b_x,c_x$ into
the viscous and thermal dissipations. For instance, the mass term is
bounded by $\eta\|b_x\|_2^2+C_\eta\|a\|_2^2$, and the pressure term
in the momentum equation by
$\eta\|b_x\|_2^2+C_\eta\|(a,c)\|_2^2$. The two coefficient
differences in the diffusive terms are bounded by
$\eta(\|b_x\|_2^2+\|c_x\|_2^2)+C_\eta\|a\|_2^2$,
using bounded $u_{2x},\theta_{2x}$. The remaining temperature
terms have the same bound with $C_\eta\|(a,c)\|_2^2$
by the displayed pointwise estimates and bounded $p_1,u_{2x}$.
Thus, for some $c_*>0$,
\[
 \frac{d}{dt}\big(\|a\|_2^2+\|b\|_2^2+C_v\|c\|_2^2\big)
 +c_*(\|b_x\|_2^2+\|c_x\|_2^2)
 \le C\|(a,b,c)\|_2^2 .
\]
The integrations are legitimate since the differences are continuous
in $H^1$ with time derivatives in $L^2H^1$.
Gronwall's inequality and the common initial data give uniqueness.
Since any sequence of relaxation parameters tending to zero has a
subsequence converging to this same limit, the entire family converges
as asserted in \eqref{limitconvergence} and away from the initial
time for the relaxing variables.

\smallskip
\noindent\textit{Step 5. Asymptotic stability of the limiting solution.}
By \eqref{limitbound}, $z^0_x,z^0_{xt}\in L^2(0,\infty;L^2)$.
Therefore $t\mapsto\|z^0_x(t)\|_2^2$ is integrable and has integrable
derivative, and hence tends to zero. By the uniform $H^2$ bound
(which extends to every time by weak lower semicontinuity and
$H^1$ continuity) and interpolation, $\|z^0(t)\|_{W^{1,\infty}}\to0$.
The formulas \eqref{profile}, \eqref{matchinf} and the equilibrium
constitutive laws for $q^0,S^0$ give the claimed asymptotic
stability. This completes the proof.
\end{proof}

\textbf{Acknowledgement}: Yuxi Hu's research is supported by the Fundamental Research Funds for the Central Universities (No. 2026ZKPYLX01) .

\textbf{Data Availibility}:  Data sharing not applicable to this article as no datasets were generated or analysed during the current study.

\textbf{Conflict of interest}: On behalf of all authors, the corresponding author states that there is no conflict of interest.

\textbf{Disclosure of AI assistance:}  
The main research ideas, mathematical framework, and proof strategies
presented in this manuscript were developed by the authors.
During the preparation of this manuscript, the authors used AI tools
to assist with language polishing, checking mathematical derivations,
and refining certain proofs. The authors take full responsibility
for the accuracy, originality, and integrity of the entire manuscript.


\begin{thebibliography}{99}\raggedright

\bibitem{BFZ}
Y. Bai, L. Fan and H. Zhao, Nonlinear stability of viscous shock profiles for a
hyperbolic system with Cattaneo's law in one-dimensional half space.
\emph{Math. Methods Appl. Sci.} \textbf{47} (2024), 5207--5242.
\href{https://doi.org/10.1002/mma.9862}{doi:10.1002/mma.9862}.

\bibitem{BHZ}
Y. Bai, L. He and H. Zhao, Nonlinear stability of rarefaction waves for a hyperbolic
system with Cattaneo's law. \emph{Commun. Pure Appl. Anal.} \textbf{20} (2021),
2441--2474. \href{https://doi.org/10.3934/cpaa.2021049}{doi:10.3934/cpaa.2021049}.

\bibitem{DZ}
J. Deng and L. Zhang, Nonlinear stability of viscous shock profiles for a hyperbolic
system with Cattaneo's law and non-convex flux.
\emph{Nonlinear Analysis} \textbf{254} (2025), Article 113749.
\href{https://doi.org/10.1016/j.na.2025.113749}{doi:10.1016/j.na.2025.113749}.

\bibitem{Goodman}
J. Goodman, Nonlinear asymptotic stability of viscous shock profiles for conservation
laws. \emph{Arch. Rational Mech. Anal.} \textbf{95} (1986), 325--344.

\bibitem{GH}
R. Guan and Y. Hu, Asymptotic stability of composite waves of viscous shock and rarefaction for relaxed compressible Navier--Stokes equations.
\emph{Calc. Var. Partial Differential Equations} \textbf{65} (2026), Paper No.~223.
\href{https://doi.org/10.1007/s00526-026-03390-6}{doi:10.1007/s00526-026-03390-6}.

\bibitem{Hong}
H. Hong, Global stability of viscous contact wave for 1-D compressible Navier--Stokes equations. \emph{J. Differential Equations} \textbf{252} (2012), 3482--3505.
\href{https://doi.org/10.1016/j.jde.2011.11.015}{doi:10.1016/j.jde.2011.11.015}.

\bibitem{HR}
Y. Hu and R. Racke, Hyperbolic compressible Navier--Stokes equations. \emph{J. Differential Equations} \textbf{269} (2020), 3196--3220.
\href{https://doi.org/10.1016/j.jde.2020.02.025}{doi:10.1016/j.jde.2020.02.025}.

\bibitem{HRB}
Y. Hu and R. Racke, Blow-up of solutions for relaxed compressible Navier--Stokes equations.
\href{https://arxiv.org/abs/2307.00987}{arXiv:2307.00987} (2023).

\bibitem{HW}
Y. Hu and X. Wang,
Asymptotic stability of rarefaction waves for hyperbolized
compressible Navier--Stokes equations,
J. Math. Fluid Mech., 25 (2023), Paper No. 90.

\bibitem{HYZ}
Y. Hu, M. Yuan and J. Zhang,
Asymptotic stability of rarefaction waves for the hyperbolized Navier--Stokes--Fourier system. To appear in \emph{Acta. Math. Sci.}
\href{https://arxiv.org/abs/2601.13193}{arXiv:2601.13193} (2026).

\bibitem{HZ}
Y. Hu and X. Zhao,
Well-posedness and relaxation limit for relaxed compressible
fluid equations in bounded domains,
Math. Methods Appl. Sci., 49 (2026), 888--915.

\bibitem{HLM}
F. Huang, J. Li and A. Matsumura,
Asymptotic stability of combination of viscous contact wave with rarefaction waves for one-dimensional compressible Navier--Stokes system.
\emph{Arch. Ration. Mech. Anal.} \textbf{197} (2010), 89--116.
\mbox{\href{https://doi.org/10.1007/s00205-009-0267-0}{doi:10.1007/s00205-009-0267-0}}.

\bibitem{HMX}
F. Huang, A. Matsumura and Z. Xin, Stability of contact discontinuities for the 1-D compressible Navier--Stokes equations. \emph{Arch. Ration. Mech. Anal.} \textbf{179} (2006), 55--77.
\href{https://doi.org/10.1007/s00205-005-0380-7}{doi:10.1007/s00205-005-0380-7}.

\bibitem{HuangWang}
F. Huang and T. Wang, Stability of superposition of viscous contact wave and rarefaction waves for compressible Navier--Stokes system. \emph{Indiana Univ. Math. J.} \textbf{65} (2016), 1833--1875.
\href{https://arxiv.org/abs/1502.00211}{arXiv:1502.00211}.

\bibitem{HXY}
F. Huang, Z. Xin and T. Yang, Contact discontinuity with general perturbations for gas motions. \emph{Adv. Math.} \textbf{219} (2008), 1246--1297.
\href{https://doi.org/10.1016/j.aim.2008.06.014}{doi:10.1016/j.aim.2008.06.014}.

\bibitem{KangVWW}
M.-J. Kang, A. F. Vasseur and Y. Wang, Time-asymptotic stability of generic Riemann
solutions for compressible Navier--Stokes--Fourier equations.
\emph{Arch. Rational Mech. Anal.} \textbf{249} (2025), Paper No. 42.
\href{https://doi.org/10.1007/s00205-025-02116-w}{doi:10.1007/s00205-025-02116-w}.

\bibitem{Kato}
T. Kato, The Cauchy problem for quasi-linear symmetric hyperbolic systems.
\emph{Arch. Ration. Mech. Anal.} \textbf{58} (1975), 181--205.
\href{https://doi.org/10.1007/BF00280740}{doi:10.1007/BF00280740}.

\bibitem{LiWangWang2018}
L.-A. Li, T. Wang and Y. Wang, Stability of planar rarefaction wave to
3D full compressible Navier--Stokes equations.
\emph{Arch. Rational Mech. Anal.} \textbf{230} (2018), 911--937.

\bibitem{LiWangWang2022}
L.-A. Li, D. H. Wang and Y. Wang, Vanishing dissipation limit to the planar
rarefaction wave for the three-dimensional compressible Navier--Stokes--Fourier
equations. \emph{J. Funct. Anal.} \textbf{283} (2022), Article 109499.

\bibitem{LWX}
L. Liu, S. Wang and L. Xu, Optimal decay rates to the contact wave for 1-D compressible Navier--Stokes equations. \emph{J. Math. Pures Appl.} \textbf{214} (2026), 103948.
\href{https://doi.org/10.1016/j.matpur.2026.103948}{doi:10.1016/j.matpur.2026.103948}.

\bibitem{LiuShock}
T.-P. Liu, Nonlinear stability of shock waves for viscous conservation laws.
\emph{Mem. Amer. Math. Soc.} \textbf{56} (1985), no. 328.

\bibitem{LXrarefaction}
T.-P. Liu and Z. Xin, Nonlinear stability of rarefaction waves for compressible
Navier--Stokes equations. \emph{Commun. Math. Phys.} \textbf{118} (1988), 451--465.

\bibitem{MNshock}
A. Matsumura and K. Nishihara, On the stability of travelling wave solutions of a
one-dimensional model system for compressible viscous gas.
\emph{Japan J. Appl. Math.} \textbf{2} (1985), 17--25.
\href{https://doi.org/10.1007/BF03167036}{doi:10.1007/BF03167036}.

\bibitem{NNK}
K. Nakamura, T. Nakamura and S. Kawashima,
Asymptotic stability of rarefaction waves for a hyperbolic
system of balance laws,
Kinet. Relat. Models, 12 (2019), 923--944.

\bibitem{NK}
T. Nakamura and S. Kawashima,
Viscous shock profile and singular limit for hyperbolic
systems with Cattaneo's law,
Kinet. Relat. Models, 11 (2018), 795--819.

\bibitem{NYZrarefaction}
K. Nishihara, T. Yang and H. Zhao, Nonlinear stability of strong rarefaction waves
for compressible Navier--Stokes equations. \emph{SIAM J. Math. Anal.}
\textbf{35} (2004), 1561--1597.
\end{thebibliography}
\end{document}